\documentclass{amsart}
\usepackage{amsthm}
\usepackage{amssymb}
\usepackage{amsfonts}
\usepackage{amsmath}
\usepackage[shortalphabetic,initials]{amsrefs}
\usepackage{graphicx}
\usepackage[colorlinks=true,linkcolor=black,citecolor=black]{hyperref}
\usepackage[capitalise]{cleveref}
\usepackage{tikz}
\theoremstyle{definition}
\newtheorem{definition}{Definition}[section]
\theoremstyle{definition}
\newtheorem{example}[definition]{Example}
\theoremstyle{definition}
\newtheorem{notation}[definition]{Notation}
\theoremstyle{definition}
\newtheorem{construction}[definition]{Construction}
\theoremstyle{remark}
\newtheorem*{remark}{Remark}
\theoremstyle{plain}
\newtheorem{theorem}[definition]{Theorem}
\theoremstyle{plain}
\newtheorem{lemma}[definition]{Lemma}
\theoremstyle{plain}
\newtheorem{proposition}[definition]{Proposition}
\theoremstyle{plain}

\theoremstyle{plain}
\newtheorem{corollary}[definition]{Corollary}
\theoremstyle{plain}

\theoremstyle{plain}

\theoremstyle{plain}

\DeclareMathOperator{\Tor}{Tor}
\DeclareMathOperator{\mdeg}{mdeg}
\DeclareMathOperator{\hdeg}{hdeg}

\DeclareMathOperator{\sign}{sign}
\DeclareMathOperator{\lcm}{lcm}
\DeclareMathOperator{\im}{im}

\numberwithin{equation}{section}
\usepackage{color}

\DeclareMathOperator{\SPAN}{span}

\begin{document}
\author{Reid Buchanan}
\address{Department of Mathematics and Computer Science, Pittsburg State University, 224 Yates Hall, Pittsburg, KS 66762}
\email{rmbuchanan@pittstate.edu}

\author{Trung Chau}
\address{Department of Mathematics, University of Manitoba, 420 Machray Hall, 186 Dysart
Road, Winnipeg, MB R3T 2N2 Canada}
\email{chauchitrung1996@gmail.com}

\author{Jeffrey Mermin}
\address{Department of Mathematics, Oklahoma State University, 401 Mathematical Sciences, Stillwater, OK 74078}
\email{mermin@okstate.edu}

\thanks{The authors thank the commutative algebra group at Oklahoma State, especially Ritika Nair, for helpful conversations.  This project had its genesis at the SLMath Connections Workshop in January 2024.  We are grateful to SLMath for its hospitality and for partial travel support. The second author  gratefully acknowledges that this research was supported in part by the Pacific Institute for the Mathematical Sciences and a grant from the Simons Foundation International [SFI-MPS-T-Institutes-00020822, OY]}.

\title{DG-resolutions via discrete Morse theory}

\begin{abstract}
  We study when minimal Morse resolutions of monomial ideals have the structure of a differentially graded algebra, expanding on recent work of Geller, Katth\"an, Martin, and Potts-Rubin \cites{GMPR,Katthan}.  We introduce an algebraic and a combinatorial condition on Morse resolutions, which we call \emph{Morse-DG} and \emph{Morse-closed}, and show that both are sufficient for the resolution to be DG.  We classify the edge ideals with Morse-closed minimal resolutions and the trees with Morse-DG minimal resolutions.
\end{abstract}

\maketitle

\section{Introduction}

Let $S=\Bbbk[x_{1}, \dots, x_{n}]$ be a polynomial ring over a field $\Bbbk$.  An $S$-module $M$ is called a DG-module if it is equipped with a \emph{differential map} $\partial:M\to M$ that is compatible with the $S$-module structure, i.e., if $M$ is an $S[\partial]$-module.  Chain complexes (and, in particular, free resolutions) are important examples of DG-modules.

When a DG-module additionally has algebra structure and the differential satisfies a Leibniz rule, we refer to it as a DG-algebra.  DG-algebras generalize the exterior algebra, which is a free resolution of $\Bbbk\cong S/(x_{1},\dots, x_{n})$.  Thus it is natural to wonder whether (minimal) free resolutions are DG-algebras; we say that a resolution is DG when it is a DG-algebra and that an ideal of $S$ is DG whenever its minimal resolution is DG.  The Taylor resolution \cite{Taylor} is DG \cite{Gemeda}, but even other simplicial resolutions \cite{BPS} are not always DG \cite{Katthan}.  The community appears to lack general tools for determining DG-ness, even for monomial ideals and especially for their minimal resolutions.

Srinivasan showed in \cite{Srinivasan} that powers of the maximal ideal are DG; this result was extended by Peeva \cite{Peeva0Borel} to Borel-fixed ideals in characteristic zero.  More recently, Katth\"an shows that a \emph{squarefree} monomial ideal is DG if and only if its Betti numbers form the $f$-vector of a simplicial cone \cite{Katthan}*{Theorem 4.1}, and that, for an arbitrary monomial ideal $I$, there exists a monomial $s$ such that $sI$ is DG \cite{Katthan}*{Theorem 2.1}.

In the last two years, Cameron, Chau, Geller, Maitra, Martin, Potts-Rubin, and Tribone \cites{CCMT,GMPR} have found some success in identifying DG-resolutions using discrete Morse theory \cites{BW,JW}, which is a combinatorial technique for building resolutions of monomial ideals that are closely related to, but smaller than, the Taylor resolution.  The main result of \cite{CCMT} is a construction of \emph{pivot resolutions}, a class of (non-minimal) simplicial resolutions which are DG and a proper subcomplex of the Taylor resolution whenever Taylor is non-minimal.  Meanwhile, \cite{GMPR}*{Theorems 6.1 and 6.2} classifies the trees and cycles whose edge ideals are DG.

The present paper is an attempt to systemize this approach.  Following \cite{GMPR}, we work from what appears to be a nonstandard perspective on Morse theory, treating the Morse resolutions as quotients of Taylor in the category of DG-modules.  We say that a Morse resolution is \emph{Morse-DG} if the quotient relationship extends to the category of DG-algebras, and we introduce a combinatorial property on a Morse matching, \emph{Morse-closedness}, which is sufficient but not necessary for a resolution to be Morse-DG.  In Example \ref{e:DGNotMorseDG}, we show that not all DG-ideals are Morse-DG; surprisingly, the Morse-DG property turns out to depend on the characteristic of $\Bbbk$ even when the minimal resolution does not.  We classify the Morse-DG trees in Theorem \ref{t:classifyDGTrees} (providing a new proof of \cite{GMPR}*{Theorem 6.1}), and the Morse-closed edge ideals in Theorem \ref{t:classifyMorseClosed}.

The paper is structured as follows.  In section \ref{s:background}, we recall background on DG-resolutions and discrete Morse theory, as well as some necessary notation for edge ideals.  Because DG-resolutions and Morse theory are not widely studied topics even in the resolutions community, we have done our best to make our treatment accessible to newcomers.  In section \ref{s:MorseDG}, we introduce Morse-DG ideals, and show that the minimal resolution of a tree is Morse-DG if and only if it has diameter at most four.  Thus, by \cite{GMPR}*{Theorem 6.1}, Morse-DG is equivalent to DG for trees, but, as we show in Example \ref{e:DGNotMorseDG}, not for edge ideals.  In section \ref{s:MorseClosed}, we formalize a proof technique introduced in  \cite{GMPR}*{Theorem 2.26} and \cite{CCMT}*{Theorem 4.2}, defining the Morse-closed property and showing that Morse-closed ideals are Morse-DG.  Finally, in sections \ref{s:classifyPrimes} through \ref{s:classifyGraphPowers}, we classify the Morse-closed powers of primes and of edge ideals, showing in all cases that these are extremely rare.

\section{Background and Notation}\label{s:background}

We endow the polynomial ring $S=\Bbbk[x_{1},\dots, x_{n}]$ with a multigrading indexed by its monomials and written multiplicatively.  That is, for every monomial $m\in S$, there is a one-dimensional $\Bbbk$-vector space $S_{m}=\Bbbk\langle m\rangle$ consisting of the multihomogeneous elements with multidegree $m$.  Viewed as a $\Bbbk$-vector space, $S$ decomposes as $S=\bigoplus_{m\in S}S_{m}$, and for all multidegrees $m$ and $m'$ we have $(S_{m})(S_{m'})\subset S_{mm'}$.

The multigraded ideals of $S$ are precisely the monomial ideals.  The twisted module $S(m^{-1})$ stands for a copy of $S$ generated in multidegree $m$; that is, $[S(m^{-1})]_{m'}$ is isomorphic (as a $\Bbbk$-vector space) to $S_{m^{-1}m'}$ (which is one-dimensional if $m'$ divides $m$ and trivial if not).  Note that $S=S(1)$.

For a monomial ideal $I$, a multigraded \emph{free resolution} of $S/I$ is a collection of multigraded modules and maps
\[
\mathbf{F}_{\bullet}:  0\to F_{p}\xrightarrow{d_{p}} F_{p-1}\xrightarrow{d_{p-1}}\dots \xrightarrow{d_{2}}F_{1}\xrightarrow{d_{1}}F_{0}\xrightarrow{d_{0}}S/I\to 0,
\]
where each $F_{i}$ is a multigraded free module, each $d_{i}$ is multigraded of multidegree $1$, and $\ker(d_{i})=\im(d_{i+1})$ for all $i$.  The resolution is \emph{minimal} if each $F_{i}$ has minimum possible rank, or (equivalently) if $\im(d_{i})\subset (x_{1},\dots, x_{n})F_{i-1}$  for all $i$.  If $\mathbf{F}_{\bullet}$ is minimal and we write $F_{i}=\bigoplus S(m^{-1})^{\beta_{i,m}}$, then we say that $\beta_{i,m}$ is the $i^{\text{th}}$ \emph{multigraded Betti number} of $I$ with multidegree $m$.

Every free resolution is a complex, so, as with any complex, it is possible to view $\mathbf{F}_{\bullet}$ as a module over $S[\partial]$ (or even over $\dfrac{S[\partial]}{(\partial^{2})}$), by setting $\mathbf{F}=\bigoplus_{i}F_{i}$ and defining the action of $\partial$ by $\partial(f)=d_{i}(f)$ whenever $f\in F_{i}$ (and extending by linearity).  Observe that $S/I=\dfrac{\ker(\partial)}{\im(\partial)}$.  The direct sum decomposition $\mathbf{F}_{\bullet}=\bigoplus F_{i}$ provides a ``homological grading'' in which $\partial$ is a map of homological degree $-1$; this grading is compatible with the multigrading on each of the $F_{i}$ in the sense that the multigrading on $\mathbf{F}_{\bullet}$ restricts to a multigrading on each $F_{i}$ and the homological grading restricts to a homological grading on each $(\mathbf{F}_{\bullet})_{m}$.  If $f\in F_{i}$ is multihomogeneous of multidegree $m$, we may view $f$ as a homogeneous element of $\mathbf{F}$ in both senses; we say that $f$ has \emph{multidegree} $m$ and \emph{homological degree} $i$.

\subsection{DG-Algebras}

It is natural to ask whether a resolution $\mathbf{F}_{\bullet}$, viewed as a module, has additional algebraic structure.  In some important cases, the answer is resoundingly positive.

\begin{example}\label{e:ExteriorAlgebra}
  Perhaps the most important example of a free resolution is the \emph{exterior algebra}.  See \cite{Eisenbud}*{Appendix A2.3} or \cite{PeevaBook}*{Section 14} for a thorough discussion.  We provide a quick-and-dirty definition of the exterior algebra on the variables of $S$ here; these may be replaced harmlessly with a multigraded regular sequence (or, at more cost, with an arbitrary list of multigraded elements:  in this case the construction below yields the \emph{Koszul complex} on those elements, which is not a resolution but still contains important information).

  For each variable $x_{j}$, define an \emph{exterior variable} $e_{j}$ of homological degree $1$ and multidegree $x_{j}$.  We impose an associative anticommutative multiplication, called the \emph{wedge product}, on the $e_{j}$, so that $e_{j_{1}}\wedge e_{j_{2}}\wedge \dots \wedge e_{j_{i}}$ has homological degree $i$ and multidegree $x_{j_{1}}x_{j_{2}}\dots x_{j_{i}}$.  The anticommutativity means that $e_{i}\wedge e_{j}=-e_{j}\wedge e_{i}$ and $e_{i}\wedge e_{i} = 0$ for all $i$ and $j$.  (The second requirement here follows straightforwardly from the first unless $\Bbbk$ has characteristic 2, in which case it is necessary to state explicitly.)  Let $E_{i}$ be the free $S$-module spanned by all wedge products of homological degree $i$; then $E_{i}$ has rank $\binom{n}{i}$ and basis consisting of wedge products of the form $e_{j_{1}}\wedge \dots \wedge e_{j_{i}}$ with $j_{1}\lneqq \dots \lneqq j_{i}$.  For a monomial $\mu=x_{j_{1}}x_{j_{2}}\dots x_{j_{i}}$ with $j_{1}\leq j_{2}\dots \leq j_{i}$, we define the exterior element $e_{\mu}$ as the wedge product $e_{\mu}=e_{j_{1}}\wedge \dots \wedge e_{j_{i}}$; this is nonzero if and only if $\mu$ is squarefree, in which case it has homological degree $\hdeg(e_{\mu})=\deg(\mu)=i$ and multidegree $\mu$.

  We also define a differential $\partial_{i}:E_{i}\to E_{i-1}$ by setting

  \[
  \partial_{i}(f e_{j_{1}}\wedge\dots \wedge e_{j_{i}}) = \sum_{\ell=1}^{i}(-1)^{\ell+1}fx_{j_{\ell}} e_{j_{1}}\wedge e_{j_{2}}\wedge \dots \wedge \widehat{e_{j_{\ell}}} \wedge \dots \wedge e_{j_{i}}
  \]
  for any $f\in S$ and any $j_{1},\dots, j_{i}$.  (The hat, as usual, means that the factor $e_{j_{\ell}}$ is omitted.)

  One may verify, with some tedium, that the $S[\partial]$ module $E=\bigoplus E_{i}$ is a minimal free resolution of $\dfrac{S}{(x_{1},\dots, x_{n})}$.  But the wedge product gives this module an associative algebra structure that has some additional nice properties:

  \begin{enumerate}
  \item The wedge product respects homological degree:  $E_{i}\wedge E_{j}\subset E_{i+j}$.
  \item The exterior variables are graded-anticommutative:  $e_{\mu}\wedge e_{\nu} = (-1)^{\hdeg(e_{\mu})\hdeg(e_{\nu})}e_{\nu}\wedge e_{\mu}$.
  \item The regular variables commute with the exterior variables:  $(f e_{\mu})\wedge (g e_{\nu}) = fg e_{\mu}\wedge e_{\nu}$.
  \item The wedge product and the exterior variables satisfy an anticommutative Leibniz rule:  $\partial(e_{\mu}\wedge e_{\nu}) = \partial(e_{\mu})\wedge e_{\nu} +  (-1)^{\hdeg(e_{\mu})}e_{\mu}\wedge \partial(e_{\nu})$.
  \item The wedge product is nontrivial.
  \end{enumerate}
\end{example}

The notion of a differential graded algebra is an attempt to generalize the nice properties of the exterior algebra.  We recall some definitions:

\begin{definition}
  A pair $(M,\partial)$ is called a \emph{DG-module} if $M$ is a (homologically) graded $S[\partial]$ module $M=\bigoplus M_{d}$ such that
  \begin{itemize}
  \item $\partial^{2}M=0$.
  \item $\partial$ has homological degree $-1$:  For all $d$, $\partial M_{d}\subset M_{d-1}$.
  \end{itemize}
\end{definition}

\begin{definition}
  A triple $(M, \partial, \star)$ is a \emph{DG-algebra} if $(M,\partial)$ is a DG-module, $M_{0}=S$, and $\star:M\times M\to M$ is an operator satisfying the additional properties:
  \begin{itemize}
  \item Associativity:  $(a\star b)\star c = a\star (b\star c)$ for all $a,b,c\in M$.
  \item Distributivity: $(a+b)\star c= a\star c + b\star c$ and $a\star (b+c)=a\star b + a\star c$ for all $a,b,c\in M$.
  \item Graded anticommutativity:  If $a\in M_{d}$ and $b\in M_{e}$, then $a\star b = (-1)^{de} b\star a$.  Also, if $d\neq 0$, $a\star a = 0$.
  \item Leibniz rule:  If $a\in M_{d}$ and $b\in M_{e}$, then $\partial(a\star b)=\partial(a)\star b + (-1)^{d}a\star \partial(b)$.
  \item Scalar commutativity:  If $a\in M_{0}=S$ and $b\in M$, then $a\star b = b\star a = ab$.
  \end{itemize}
\end{definition}

\begin{remark}
  Without the scalar commutativity requirement, we could make any DG-module into a DG algebra by using the trivial multiplication $a\star b=0$ for all $a,b$.  (The Leibniz rule prevents us from using the slightly less trivial rule $a\star b =0$ whenever $a$ and $b$ both have positive homological degree.)  The requirement that $\star$ commute with scalar multiplication is equivalent to requiring that $M$ is an $S$-algebra, so this is a very natural way to ensure the DG-algebra structure is non-trivial.
\end{remark}

\begin{definition}
A DG-algebra is called a \emph{DG-resolution} if in addition it satisfies $\dfrac{\ker \partial}{\im \partial} = \left(\dfrac{\ker\partial}{\im \partial}\right)_{0} \cong \dfrac{S}{\im \partial_{1}}$.  Equivalently, a \emph{DG-resolution of $S/I$} is a resolution of $S/I$ together with a multiplication $\star$ that satisfies the conditions of a DG-algebra.
\end{definition}

A natural question is which monomial ideals $I$ have DG-resolutions.  It turns out that the Taylor resolution (\cite{Taylor}), a (usually highly nonminimal) resolution, is always a DG-resolution (\cite{Gemeda} or \cite{PeevaBook}*{Proposition 31.3}). We recall the construction of the Taylor resolution below.

\begin{notation}\label{n:sign}
For a permutation $\alpha$ in a finite symmetric group $\mathcal{S}_{n}$, recall that the \emph{sign} of $\alpha$ is defined to equal $+1$ if $\alpha\in \mathcal{A}_{n}$ is the product of an even number of transpositions, and to equal $-1$ if not.

Now let $\sigma$ and $\tau$ be finite disjoint subsets of a totally ordered set.  Define the \emph{sign function} $\sign(\sigma,\tau)$ to be the sign of the unique permutation of $\sigma\cup \tau$  that transforms the natural ordering of $\sigma\cup\tau$ into the concatenation of the natural orderings of $\sigma$ and $\tau$.  For example, if $\sigma=\{1,3\}$ and $\tau=\{2,4\}$, then the concatenation $1324$ is obtained from the  natural ordering $1234$ by the transposition $(2\;\; 3)$, so we have $\sign(\sigma,\tau)=-1$.

More generally, if $\sigma$ and $\tau$ are not disjoint, we find it convenient to set $\sign(\sigma,\tau)=0$.
\end{notation}

\begin{remark}
    The definition of the sign function given in Notation \ref{n:sign} is one of many variations of an orientation function, but is more robust than the version usually defined when studying simplicial resolutions.  For example, in \cite{PeevaBook}*{Section 57}, the orientation function is defined as $[\sigma,\tau]=\pm 1$ for $\tau$ a facet of $\sigma$ only.  In this setting, $[\sigma,\tau]=\sign(\sigma\smallsetminus\tau,\tau)$.  Consequently, the coefficient on the differential in Construction \ref{c:taylor} below will look unnecessarily complicated to experts.  However, Proposition \ref{p:TaylorIsDGR} requires the full power of the sign function as defined in Notation \ref{n:sign}.
\end{remark}

\begin{construction}\label{c:taylor}
  Let $I=(g_{1},\dots, g_{s})$ be a monomial ideal.  The Taylor resolution of $I$ is the free module with basis given by formal symbols of the form $[\sigma]=[g_{j_{1}},\dots, g_{j_{i}}]$ for subsets $\sigma=\{g_{j_{1}},\dots,g_{j_{i}}\}\subset \{g_{1},\dots, g_{s}\}$ with $j_{1}<\dots <j_{i}$.  The symbol $[\sigma]$ has homological degree $i=|\sigma|$ and multidegree $\mdeg(\sigma)=\lcm(g_{j_{1}},\dots, g_{j_{i}})$.

The differential is given by $\partial([\sigma])=\displaystyle\sum_{\substack{\tau\subset\sigma \text{ is}\\\text{a facet}}}\sign(\sigma\setminus \tau,\tau)\dfrac{\mdeg(\sigma)}{\mdeg(\tau)}[\tau]$.

\end{construction}

\begin{proposition}[Gemeda \cite{Gemeda}]\label{p:TaylorIsDGR}
  The Taylor resolution of a monomial ideal is a DG-resolution, with multiplication defined by the rule
  \[
  [\sigma]\star [\tau] =\sign(\sigma,\tau)\dfrac{\mdeg(\sigma)\mdeg(\tau)}{\mdeg(\sigma\cup \tau)}[\sigma\cup\tau]
\]

\end{proposition}

It is natural to wonder whether other resolutions, and in particular minimal resolutions, are DG-resolutions.  Unfortunately, the answer turns out to be negative in general.  One of the first examples, due to Avramov \cite{Avramov}*{2.2 Example I}, will prove important to our classifications later in the paper.

\begin{example}[Avramov]\label{e:KatthanNotDG}
  Let $I=(ab,bc,cd,de,ef)\subset \Bbbk[a,b,c,d,e,f]$ be the edge ideal of the path graph $P_{6}$.  The minimal resolution of $I$ is not a DG-resolution.  (The language of edge ideals was not available in 1981, so Avramov's original example is a depolarization of $I$ using only four variables.)
\end{example}

One of the standard ways to build algebras is by taking the quotient of a larger algebra by an ideal.  Because the Taylor resolution is already a DG-algebra, it is a natural starting point for such an operation.
Like all  resolutions, the Taylor resolution contains the minimal resolution as a direct summand.  Thus, when we view Taylor as a DG-module, the minimal resolution is a quotient.  If the minimal resolution were to remain a quotient when we view Taylor as an algebra, it ought to be an DG-resolution as well.  To formalize this idea, we define a DG-ideal.

\begin{definition}
  Let $(A,\partial,\star)$ be a DG-algebra.  We say that $B\subset A$ is a \emph{DG-ideal of $A$} if:
  \begin{itemize}
  \item $B\cap A_{0}=(0)$.
  \item $B$ is an $S$-submodule of $A$.
  \item $B$ is closed under $\partial$.  That is, if $b\in B$, then $\partial(b)\in B$.
  \item $B$ is absorptive under $\star$.  That is, if $a\in A$ and $b\in B$, then $a\star b\in B$.
  \end{itemize}
\end{definition}

\begin{proposition}\label{p:quotientByIdealIsDG}
  Suppose $A$ is a DG-algebra and $B$ is a DG-ideal of $A$.  Then $A/B$ is a DG-algebra (with $\star$ inherited from $A$).
\end{proposition}

The primary tool that commutative algebraists have used to view resolutions (minimal or otherwise) as quotients of the Taylor resolution is discrete Morse theory.  We review the basics in the next subsection.

\subsection{Discrete Morse Theory}

Discrete Morse theory is a way of building downward from the Taylor resolution toward the minimal resolution of a monomial ideal.

Let $I=(g_{1},\dots, g_{s})$.  The standard basis for the Taylor resolution of $I$ is given by formal symbols $[\sigma]$ corresponding to subsets $\sigma\subset \{g_{1},\dots, g_{s}\}$.  These subsets naturally form a Boolean lattice under inclusion, and we see that $\partial([\tau])$ has a nonzero coefficient on $[\rho]$ if and only if $\tau$ covers $\rho$ in this lattice.  The Taylor resolution is non-minimal if and only if one of the nonzero coefficients is a scalar, if and only if there exist subsets $\tau$ covering $\rho$ with $\mdeg(\tau)=\mdeg(\rho)$.  The fundamental intuition of discrete Morse theory is that we ought to be able to delete such pairs $(\tau, \rho)$ from the Boolean lattice, and  the resulting poset should describe a new, smaller resolution.

We make this precise as follows.

\begin{lemma}\label{l:keyLemmaOfMorseTheory}
  Let $I=(g_{1},\dots,g_{s})$ be a monomial ideal, with Taylor resolution $\mathbb{T}$.  Suppose that $\tau=\rho\cup\{g_{j}\}$ are subsets of $\{g_{1},\dots, g_{s}\}$, and $\mdeg(\tau)=\mdeg(\rho)$.  Then the trivial complex $\mathcal{F}:0\to S[\tau] \to S\cdot\partial([\tau])\to 0$ is a direct summand of $\mathbb{T}$.  In particular, the quotient $\mathbb{G}=\dfrac{\mathbb{T}}{\mathcal{F}}$ is a resolution of $I$.
\end{lemma}

\begin{remark}
With notation as in Lemma \ref{l:keyLemmaOfMorseTheory}, the smaller resolution $\mathbb{G}$ has a non-minimal generating set consisting of formal symbols $[\sigma]$ for every subset $\sigma$ of $\{g_{1},\dots, g_{s}\}$, and the formulas for the differential are unchanged from the Taylor differential.  Since we are taking a quotient by $\mathcal{F}$, we have $[\tau]=0$ and $\partial[\tau]=0$; that is, $[\rho]$ is equal to an $S$-linear combination of the other subsets of $\tau$.  In particular, $\mathbb{G}$ has basis consisting of formal symbols $[\sigma]$ for every subset $\sigma\neq\rho,\tau$, and the formula for every $\partial([\sigma])$ in the new basis becomes more complicated.  It is customary to abuse notation by referring to the new basis elements as $[\sigma]$ rather than, for example, to emphasize the quotient space by calling them $\overline{[\sigma]}$.
\end{remark}

Unfortunately, the Taylor resolution is in general not close to minimal, so making a single cancellation-and-quotient, as in Lemma \ref{l:keyLemmaOfMorseTheory}, is usually insufficient to find the minimal resolution of $I$.  We could apply Lemma \ref{l:keyLemmaOfMorseTheory} (or a sufficiently close analog) to $\mathbb{G}$ inductively until we reach the minimal resolution, but doing so is computationally prohibitive and offers very little intuition.  Instead, we'd like to cancel many pairs of basis elements simultaneously.  The state of the art here is the \emph{Morse matching}.

\begin{definition}\label{d:MorseDiGraph}
  Let $I=(g_{1},\dots, g_{s})$ be a monomial ideal, and let $\mathbb{T}$ be the Taylor resolution of $I$.  Let $\mathcal{P}$ be the poset of all subsets of $\{g_{1},\dots, g_{s}\}$, ordered by inclusion.  Define a directed graph $G=(V,E)$ where $V$ is the vertices of $\mathcal{P}$ and $E$ is the Hasse diagram of $\mathcal{P}$, consisting of directed edges from $\rho\cup \{j\}$ to $\rho$ for all $j\not\in\rho$.  We say that a set of edges $A\subset E$ is a \emph{Morse matching} if it satisfies the three properties:

  \begin{itemize}
  \item $A$ is a matching:  Distinct edges in $A$ are disjoint.
  \item $A$ is acyclic:  If we reverse the arrows on every edge in $A$, the resulting collection of edges $(E\smallsetminus A) \cup A^{\ast}$  does not contain a directed cycle.
  \item $A$ is homogeneous:  If $A$ contains the edge from $\tau$ to $\rho$, then $\mdeg(\tau)=\mdeg(\rho)$.
  \end{itemize}

  If $A$ is a Morse matching, we set $A^{+}$ equal to its set of tails, \[A^{+}=\{\tau: \text{ There exists $\rho$ with } (\tau\to\rho)\in A\}.\]
\end{definition}

\begin{construction}\label{c:MorseResolution}  Let $I=(g_{1},\dots, g_{s})$ be a  monomial ideal, and let $\mathbb{T}$ be the Taylor resolution of $I$.  Suppose that $A$ is a Morse matching.  For every edge $e=(\tau_{e}\to \rho_{e})\in A$, the trivial complex $\mathbf{F}_{e}:0\to S[\tau_{e}]\to S\cdot \partial[\tau_{e}]\to 0$ is a direct summand of $\mathbb{T}$.  Set $\mathcal{I}_{A}=\bigoplus_{e\in A}\mathbf{F}_{e}$.  Then the quotient $\mathbb{G}=\mathbb{T}/\mathcal{I}_{A}$ is a resolution of $I$.  Furthermore, the collection of Taylor symbols $\overline{[\sigma]}$ that do not appear in any edge of $A$ forms a basis for $\mathbb{G}$.  It is customary to abuse notation by referring to these symbols as $[\sigma]$ rather than $\overline{[\sigma]}$.
\end{construction}

\begin{proof}
  For an actual proof, see \cite{BW}.  Briefly, the homogeneity guarantees that the coefficient $a_{\tau_{e},\rho_{e}}$ on $[\sigma_{e}]$ in $\partial[\tau_{e}]$ is a scalar, so that $\mathbf{F}_{e}$ is a summand of $\mathbb{T}$.  The acyclicity and disjointness mean that, in the quotient, we may use the relations $\overline{\partial [\tau_{e}]}=0$ to rewrite $\overline{\rho_{e}}$ uniquely in terms of the surviving $\overline{[\sigma]}$, so that these do form a basis.

\end{proof}

\begin{definition} Let $I$ be a monomial ideal, and $A$ a Morse matching on its generators.  The resolution $\mathbb{G}$ arising from $A$ in Construction \ref{c:MorseResolution} is called the \emph{Morse resolution} induced by $A$.  If $\mathbb{G}$ is a minimal resolution, we say that $A$ is a \emph{complete} Morse matching.
\end{definition}

For any given ideal, it can be difficult to find a complete Morse matching.  (In fact, in many cases this is impossible:  for example, the space of Morse matchings is always characteristic-independent, but there exist monomial ideals whose minimal resolution depends on the characteristic of $\Bbbk$.)  Finding recipes for large Morse matchings is an ongoing direction of active research; to the best of our knowledge the most general constructions producing the largest matchings are the Lyubeznik method (\cite{BW}), prunings (\cite{AMFRG}), and the generalized Barile-Macchia algorithm (\cite{ChauKara}).

Our project, locating minimal DG-resolutions, requires us to focus on ideals and matchings that do yield a minimal Morse resolution.  In the language of Construction \ref{c:MorseResolution}, we are looking for  ideals and complete Morse matchings for which the trivial complex $\mathcal{I}_{A}$ is a DG-ideal.  It is immediate that $\mathcal{I}_{A}$ is closed under $\partial$, so we need to establish only that it is absorptive under $\star$.  A sufficient condition, which we call \emph{Morse-closed}, is introduced in section \ref{s:MorseClosed}.

\subsection{Graphs and Edge Ideals}

Recall that an (undirected) graph $G=(V,E)$ consists of a collection of vertices $V=\{x_{1},\dots, x_{n}\}$ and a collection of edges $E=\{(x_{i},x_{j})\}\subset V\times V$.  We say that $G$ is \emph{simple} if it contains no loops (i.e., if $(x_{i},x_{j})$ is an edge, then $i\neq j$) and no repeated edges (i.e., $E$ is a set and not a multiset).

\begin{definition}\label{d:edgeIdeal}  Let $G$ be a simple graph.  Then the \emph{edge ideal} of $G$ is $I_{G}=(x_{i}x_{j}:(x_{i},x_{j})\in E)\subset \Bbbk[V]$.
\end{definition}

We apply a standard abuse of notation, confusing the edges of a graph with the generators of its edge ideal.  Thus for example if $G$ is a triangle we will write $G=(x_{1}x_{2},x_{2}x_{3},x_{3}x_{1})$ instead of the more unwieldy $E_{G}=\{(x_{1},x_{2}),(x_{2},x_{3}), (x_{3},x_{1})\}$.

Edge ideals have received a lot of attention in the last twenty years or so because many standard combinatorial properties of $G$ can be translated into algebraic properties of $I_{G}$, and vice-versa; see \cites{HVT,MV}.  Building graphs with various combinatorial properties has allowed edge ideals to provide important examples (and counterexamples) in a variety of algebraic contexts.

\begin{example}\label{e:pathsAndCycles}  Two classes of graphs which will be important throughout the paper are paths and cycles.  For any $n\geq 2$, the \emph{path graph} $P_{n}$ consists of $(n-1)$ edges $(x_{1}x_{2}, x_{2}x_{3}, \dots, x_{n-1}x_{n})$ forming a path on $n$ vertices, and for $n\geq 3$ the \emph{cycle graph} $C_{n}$ consists of $n$ edges $(x_{1}x_{2},\dots, x_{n-1}x_{n}, x_{n}x_{1})$ forming a cycle on $n$ vertices.

\begin{figure}[hbt!]
    \centering
    \begin{tabular}{ccccc}
        \begin{tikzpicture}[scale=0.75,fill=white,radius=10pt]
        \draw (0,0) -- (2,0) -- (4,0);
      \filldraw (0,0) circle node{$x_1$};
      \filldraw (2,0) circle node{$x_2$};
      \filldraw (4,0) circle node{$x_3$};
    \end{tikzpicture} &&&& \begin{tikzpicture}[scale=0.75,fill=white,radius=10pt]
        \draw (0,0) -- (2,0) -- (4,0) -- (6,0);
      \filldraw (0,0) circle node{$x_1$};
      \filldraw (2,0) circle node{$x_2$};
      \filldraw (4,0) circle node{$x_3$};
      \filldraw (6,0) circle node{$x_4$};
    \end{tikzpicture} \\
    &&&&\\
    &&&&\\
     \begin{tikzpicture}[scale=0.75,fill=white,radius=10pt]
        \draw (0,0) -- (3,0) -- (1.5,2.3) -- cycle;
      \filldraw (1.5,2.3) circle node{$x_1$};
      \filldraw ( 0 , 0 ) circle node{$x_3$};
      \filldraw ( 3 , 0 ) circle node{$x_2$};
    \end{tikzpicture}
         &&&&  \begin{tikzpicture}[scale=0.75,fill=white,radius=10pt]
        \draw (0,0) -- (2.5,0) -- (2.5,2.5) -- (0,2.5) -- cycle;
      \filldraw ( 0 , 0 ) circle node{$x_4$};
      \filldraw (2.5, 0 ) circle node{$x_3$};
      \filldraw ( 0 ,2.5) circle node{$x_1$};
      \filldraw (2.5,2.5) circle node{$x_2$};
    \end{tikzpicture}
    \end{tabular}
    \caption{Pictures of $P_3$, $P_4$, $C_3$, and $C_4$.}
    \label{fig:placeholder}
\end{figure}
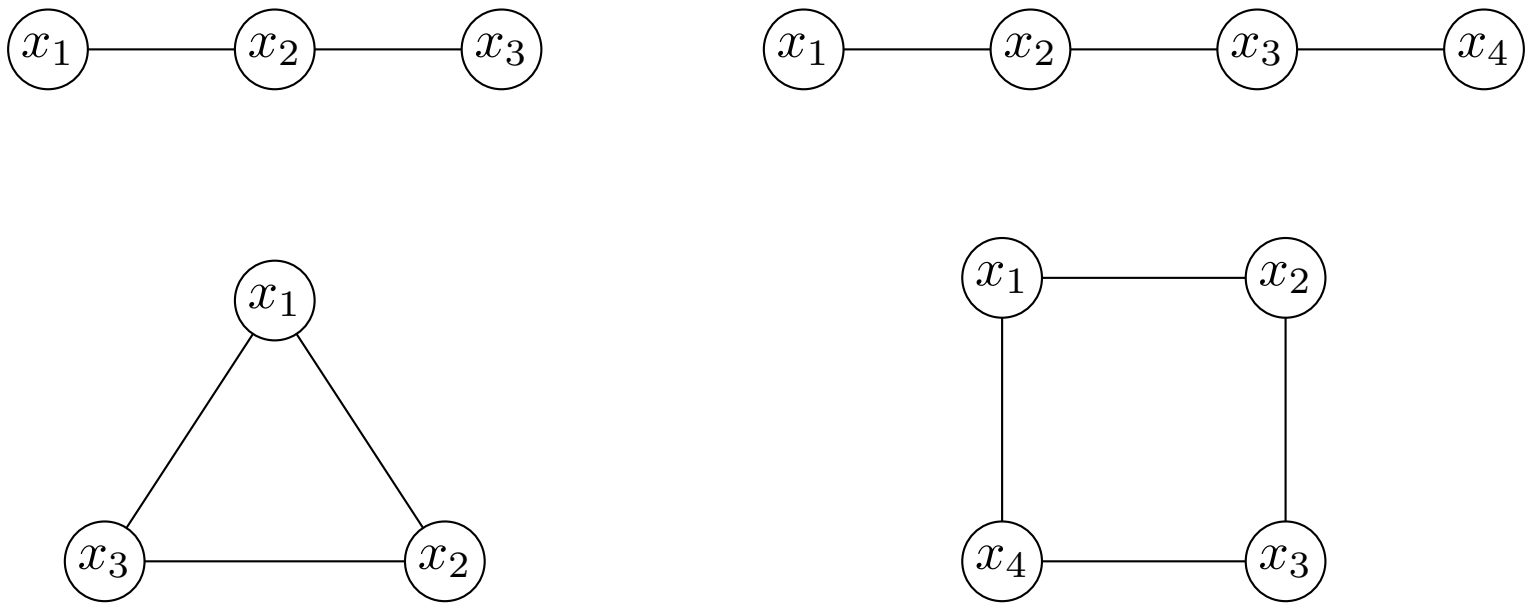
\end{example}

One important combinatorial concept, which we use throughout the paper, is the induced subgraph.

\begin{definition}\label{d:inducedSubgraph}  Let $G=(V,E)$ be a graph and $W\subset V$ be a subset of its vertices.  The \emph{induced subgraph} $G_{W}$ is the graph consisting of all edges of $G$ which are contained in $W$,
  \[ G_{W}=(W, E_{W}=\{(x_{i},x_{j})\in E: x_{i},x_{j}\in W\}).\]
\end{definition}

Observe that the edge ideal $I_{G_{W}}$ is the minor of $I_{G}$ obtained by setting $x_{i}$ to zero for all $x_{i}\not\in W$.

Finally, we record some standard vocabulary about graphs that appears in the paper.

\begin{definition}\label{d:treesChordal}  If $G$ is a connected graph with no induced cycles (i.e., induced subgraphs isomorphic to $C_{n}$), we say that $G$ is a \emph{tree}.  If the only induced cycles are isomorphic to $C_{3}$ we say that $G$ is \emph{chordal}.
\end{definition}

\begin{definition}\label{d:whiskerEar}  Let $G=(V,E)$ be a graph, and suppose $v\in V$ is a vertex.  The \emph{degree} of $v$ is the number of edges containing $v$.  Vertices of degree one are called \emph{whiskers}, and vertices of degree two are called \emph{ears}.
\end{definition}

\section{Morse-DG ideals}\label{s:MorseDG}  The purpose of this paper is to demonstrate that it's possible, in some very limited settings, to use Morse theory to establish that an ideal is DG.  We begin with some definitions.

\begin{definition}\label{d:MorseDG}
  Let $I$ be a monomial ideal with Morse matching $A$, and suppose that the trivial complex $\mathcal{I}_{A}$ is a DG-ideal of the Taylor resolution.  We say in this situation that $A$ is a \emph{DG-matching} for $I$.  If $A$ is also a complete Morse matching, we say that $A$ is a \emph{Morse-DG matching}.  When $I$ admits a Morse-DG matching, we say that $I$ is \emph{Morse-DG}.
\end{definition}

The next result is immediate from Proposition \ref{p:quotientByIdealIsDG}.

\begin{theorem}\label{t:MorseDGIsDG}
  Suppose $I$ is Morse-DG.  Then $I$ is DG.
\end{theorem}

In  principle, to show that a matching is Morse-DG, one has to show that $\mathcal{I}_{A}$, spanned by elements of the form $[\sigma]$ and $\partial[\sigma]$, is absorptive under multiplication.  This means showing that both $[\sigma]\star[\rho]$ and $\partial[\sigma]\star[\rho]$ are contained in $\mathcal{I}_{A}$, for all $\sigma\in A^{+}$ and all $\rho$.  Thankfully, it is sufficient to verify only the first of these.

\begin{lemma}\label{lem:sufficient-condition-Morse-DG}
    Let $I$ be a monomial ideal with a complete Morse matching $A$. If $\sigma\star\rho\in \mathcal{I}_{A}$ for any  $\sigma\in A^{+}$ and any  Taylor symbol $\rho$, then $A$ (and hence $I$)  is Morse-DG.
\end{lemma}

\begin{proof}
    It suffices to show that, for Taylor symbols $[\sigma]$ and $[\rho]$, with $\sigma\in A^{+}$, we have  $(\partial[\sigma])\star [\rho]\in \mathcal{I}_{A}$.

 We have $[\sigma]\star [\rho]\in \mathcal{I}_{A}$.  It follows that $\partial[\sigma\star \rho] \in \mathcal{I_{A}}$. By Leibniz's rule, we compute
  \[
  \partial[\sigma\star \rho] =(\partial[\sigma])\star [\rho] \pm [\sigma]\star\partial[\rho].
  \]
  Writing $\partial[\rho]= \sum f_{\tau}[\tau]$, we have $[\sigma]\star\partial[\rho]=\sum f_{\tau}([\sigma]\star [\tau])$. Each summand is contained in $\mathcal{I}_{A}$. Thus  we conclude that $(\partial[\sigma])\star [\rho]\in \mathcal{I}_{A}$, as desired.
\end{proof}

\begin{example}\label{e:DGMorse}
    The edge ideal $I_{E_{6}}=(ab,bc,cd,de,cz)\subseteq \Bbbk[a,b,c,d,e,z]$ of the $E_{6}$ graph (see Figure~\ref{fig:E5Sec3}) is Morse-DG.
    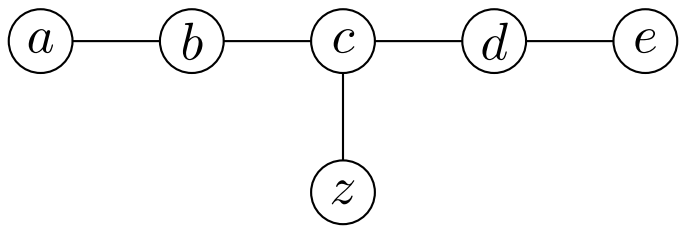
\begin{figure}[hbt!]
    \centering
    \begin{tikzpicture}[fill=white,radius=6pt]
      \draw (-2, 0) -- ( 2, 0);
      \draw ( 0, 0) -- ( 0,-1);

      \filldraw (-2, 0) circle node{$a$};
      \filldraw (-1, 0) circle node{$b$};
      \filldraw ( 0, 0) circle node{$c$};
      \filldraw ( 1, 0) circle node{$d$};
      \filldraw ( 2, 0) circle node{$e$};
      \filldraw ( 0,-1) circle node{$z$};
    \end{tikzpicture}
    \caption{The graph $E_{6}$.}\label{fig:E5Sec3}
  \end{figure}
    Set $f_{1}=ab$, \dots, $f_{5}=cz$.  We abuse notation by writing sets of generators as lists of numbers in the natural way, so that for example $\sigma_{123}$ stands for $\{f_{1},f_{2},f_{3}\}=\{ab,bc,cd\}$.  Consider the matching
    \begin{multline*}
      A=\{(\sigma_{12345}\to \sigma_{1245}), (\sigma_{1234}\to \sigma_{124}), (\sigma_{1235}\to \sigma_{135}), (\sigma_{1345}\to \sigma_{145}),\\
      (\sigma_{2345}\to \sigma_{245}),
         (\sigma_{123}\to \sigma_{13}), (\sigma_{125}\to \sigma_{15}), (\sigma_{234}\to \sigma_{24}), (\sigma_{345}\to \sigma_{45})\}.
    \end{multline*}
    It is straightforward to verify that $A$ is a complete Morse matching. To show that $\mathcal{I}_A$ is a DG-ideal, it suffices to show that whenever $(\sigma\to \tau)\in A$, we have $[\sigma]\star [\sigma']\in \mathcal{I}_A$ for all $[\sigma']$ (see the proof of Proposition~\ref{prop:Morse-closed-implies-DG}). If $\sigma'\cap\sigma \neq \varnothing$, then $[\sigma]\star [\sigma']=0\in \mathcal{I}_A$, as desired. We thus may assume that $\sigma'\cap \sigma = \varnothing$.

    There are twelve multiplications to check; eleven of them are straightforward, for example, $\sigma_{1235}\star \sigma_4 = -d \sigma_{12345} \in \mathcal{I}_A$.  The remaining case is $\sigma_{125}\star \sigma_4=-\sigma_{1245}$; since $\sigma_{1245}\not\in A^{+}$ it is not immediate that $\sigma_{1245}\in \mathcal{I}_{A}$.  However, we have
    \[ \sigma_{1245} = \partial(\sigma_{12345}) -a\sigma_{2345} + \sigma_{1345}  +e\sigma_{1235} - z\sigma_{1234}  \in \mathcal{I}_A,\]
    as required.
\end{example}

\begin{example}\label{e:P6NotDGMorse}
The edge ideal of the path $P_{6}$ of length five is not Morse-DG.

This follows immediately from Avramov's Example \ref{e:KatthanNotDG}, that $I_{P_{6}}$ is not DG.  But an elementary argument is available.

Write $I=I_{P_{6}}=(ab,bc,cd,de,ef)=(g_{1},\dots, g_{5})$.  Index the Taylor symbols with subsets of $\{1,2,3,4,5\}$ in the obvious way, so that for example $[\sigma_{123}]$ stands for $[g_{1},g_{2},g_{3}]$.

  Suppose instead that $P_{6}$ is Morse-DG.  Then there exists a Morse-DG matching $A$; we may verify straightforwardly that $A^{+}$ contains $[\sigma_{12345}]$, $[\sigma_{1234}]$, $[\sigma_{2345}]$, and either $[\sigma_{1235}]$ or $[\sigma_{1345}]$ (but not both).  Without loss of generality, assume $A^{+}$ contains $[\sigma_{1235}]$.  The homological-degree four part of $\mathcal{I}_{A}$ is generated by $(\partial[\sigma_{12345}], [\sigma_{1234}], [\sigma_{1235}], [\sigma_{2345}])$ and in particular does not contain $[\sigma_{1345}]$.  On the other hand, $A$ must contain the arrow $[\sigma_{345}]\to [\sigma_{35}]$, so we have $[\sigma_{345}]\in \mathcal{I}_{A}$.  Since $A$ is Morse-DG, it follows that $[\sigma_{1}]\star[\sigma_{345}]=[\sigma_{1345}]\in \mathcal{I}_{A}$, a contradiction.
\end{example}

\begin{example}\label{e:DGNotMorseDG}
  We consider the edge ideal $I_{K_4}$ of the complete graph $K_4$ on four vertices. This ideal is Morse-DG if the base field $\Bbbk$  has characteristic two, and is not Morse-DG if $\Bbbk$  has characteristic zero. Moreover $I_{K_4}$ is DG in all characteristics.
    This example illustrates both that Morse-DG is a stronger property than DG, and that Morse-DG is a characteristic-dependent property.

    To see that $K_{4}$ is not Morse-DG (in characteristic zero) we require some notation.  Fix the lexicographically ordered generating set $(g_{1},\dots, g_{6})=(ab,ac,ad,bc,bd,cd)$, and index Taylor symbols by subsets of $\{1,\dots, 6\}$ in the obvious way, so that for example $\sigma_{123}=\{ab,ac,ad\}$.

    Suppose that $A$ is a Morse-DG matching for $I_{K_{4}}$.  Then, from the Poincar\'{e} series, $\mathcal{I}_{A}$ must contain $\mathbb{T}_{\geq 4}$, the part of the Taylor resolution with homological degree at least four.  It follows that $\mathcal{I}_{A}$ contains the ten-dimensional subspace $\partial(\mathbb{T}_{4})$ of $\mathbb{T}_{3}$.  Meanwhile, $A^{+}$ must contain $\sigma_{124}$, $\sigma_{135}$, $\sigma_{236}$, and $\sigma_{456}$, the Taylor symbols corresponding to the induced $3$-cycles (which are the only homological degree 3 symbols with multidegree not equal to $abcd$).  Returning to the  Poincar\'{e} series, $A^{+}$  must contain three Taylor symbols of homological degree three and multidegree $abcd$.  Thus, the set of targets $A^{-}$ contains $\sigma_{16}$, $\sigma_{25}$, and $\sigma_{34}$, the only symbols of homological degree $2$ and multidegree $abcd$.  So $A^{+}$ contains $\sigma_{X}$, $\sigma_{Y}$, and $\sigma_{Z}$ for some $X$ containing $\{1,6\}$, some $Y$ containing $\{2,5\}$, and some $Z$ containing $\{3,4\}$.  It follows that $\mathcal{I}_{A}$ is generated as a DG-ideal by $\mathbb{T}_{\geq 4}$, $\Delta=(\sigma_{124}, \sigma_{135},\sigma_{236}, \sigma_{456})$, and $(\sigma_{X},\sigma_{Y},\sigma_{Z})$.  There are thus 64 possibilities for $\mathcal{I}_{A}$, which we may compute exhaustively using software such as Macaulay 2 \cite{GS}.

    Since $A$ is Morse-DG, $\mathcal{I}_{A}$ must contain $\partial(\sigma_{124})\star\sigma_{3}$ and its orbit under the action of the symmetric  group $\mathcal{S}_{4}$. Now let $m=(abcd)^{2}$ and consider the multidegree-$m$ slice of $(\mathcal{I}_{A})_{3}$.  Let $V$ be the $\Bbbk$-vector space \[
    abcd\SPAN(\partial(\mathbb{T}_{4}), d\sigma_{124}, c\sigma_{135}, b\sigma_{236}, a\sigma_{456}).
    \]
    Then $(\mathcal{I}_{A})_{3,m}$ is the $17$-dimensional space $V+abcd\SPAN(\sigma_{X},\sigma_{Y},\sigma_{Z})$.   Setting $W$ equal to  the $\Bbbk$-space spanned by the orbit of $bcd(\partial\sigma_{124})\star\sigma_{3}=a(-\sigma_{234}+\sigma_{134}+\sigma_{123})$
    we have that $(\mathcal{I}_{A})_{3,m}$ contains $V+W=V+(\sigma_{156}-2\sigma_{356})$.

    In characteristic zero, no choice of $X$, $Y$, and $Z$ admits this containment, so $I_{K_{4}}$ is not DG-Morse.  To see that $G$ is DG-Morse in characteristic two, we may simply choose one of the many complete Morse matchings using $X=\{1,5,6\}$.

    To see that $I_{K_{4}}$ is DG in general, observe that the DG-ideal $\mathcal{J}=(\mathbb{T}_{\geq 4}, \Delta, \sigma_{136}, \sigma_{346}-\sigma_{345},\sigma_{125})$ is such that $\dfrac{\mathbb{T}}{\mathcal{J}}$ minimally resolves $G$.
\end{example}

\begin{remark}\label{r:KatthanQuotient}
  The ideal of Example \ref{e:DGNotMorseDG} is DG because its minimal resolution is a quotient of the Taylor resolution by a DG-ideal.  Katth\"an shows in \cite{Katthan}*{Theorem 3.6} that every minimal DG-resolution of a squarefree monomial ideal arises as a quotient by a DG-ideal in this way.  Unfortunately, the DG-ideal in this case contains generators like $\sigma_{346}-\sigma_{345}$ and cannot be written as a ``monomial'' ideal of the Taylor algebra.  Consequently, this ideal does not arise from the purely combinatorial construction of Morse theory.  We wonder if a more robust (and necessarily algebraic rather than combinatorial) version of Morse theory exists that allows for arrows like $(\sigma_{346}-\sigma_{345}\to \sigma_{34})$.
\end{remark}

We would like to show that Morse-DG ideals respect the taking of minors.

\begin{definition}\label{d:minorIdeal}
For a monomial ideal $I$ and a multidegree $m$, let  $I_{\leq m}$ denote the ideal generated by all monomials of $I$ dividing $m$.  We refer to $I_{\leq m}$ as a \emph{minor ideal} of $I$, because, in the case where $I$ is the edge ideal of a graph, $I_{\leq m}$ corresponds to the minor graph obtained by deleting some vertices.  (The concept of a minor graph is more general, but we do not consider other kinds of minor graphs in this paper.)
\end{definition}

\begin{lemma}\label{l:DGMorseMinors}
  Suppose that $I$ is Morse-DG, and $m$ is a multidegree.  Then $I_{\leq m}$ is also Morse-DG.
\end{lemma}

\begin{proof}
  By assumption, $I$ admits a Morse-DG matching $A$.  We claim that $A_{\leq m}$, consisting of all arrows in $A$ between Taylor symbols of multidegree dividing $m$, is a Morse-DG matching for $I_{\leq m}$.  First, observe that $A_{\leq m}$ is a complete Morse matching:  $A_{\leq m}$ is a Morse matching because it is a subset of the Morse matching $A$.  To see that $A_{\leq m}$ is complete, observe that for every multidegree $\mu\leq m$, we have $(\mathcal{I}_{A_{\leq m}})_{\mu}=(\mathcal{I}_{A})_{\mu}$:  Both are spanned by expressions of the form $\dfrac{\mu}{\mdeg(\sigma)}[\sigma]$ and $\dfrac{\mu}{\mdeg(\sigma)}\partial[\sigma]$ where $\sigma$ ranges over the elements of $A^{+}$ with multidegree dividing $\mu$.  Thus $(\mathbb{G}_{A_{\leq m}})_{\mu}=(\mathbb{G}_{A})_{\mu}$ for every such $\mu$, and in particular their differential matrices are the same.  (The formula for the differentials may be found in \cite{BW}*{Lemma 7.7}.)  Since $\mathbb{G}_{A}$ is minimal, its differential matrix contains no nonzero scalars; we conclude that $\mathbb{G}_{A_{\leq m}}$ is minimal as well.

  To see that $\mathcal{I}_{A_{\leq m}}$ is a DG-ideal of $\mathbb{T}_{I_{\leq m}}$, let $[\sigma]\in (A_{\leq m})^{+}$.  We must show that $\partial[\sigma]$ and $[\sigma]\star [\tau]$ are also in $\mathcal{I}_{A_{\leq m}}$, for all $\tau$ of multidegree dividing $m$.  We have $\partial[\sigma]\in \mathcal{I}_{A}$; since $\mdeg \partial[\sigma]=\mdeg\sigma\leq m$, it follows that $\partial[\sigma]\in (\mathcal{I}_{A})_{\leq m}$ as required.  If $\sigma \cap \tau\neq \varnothing$, we have $[\sigma]\star [\tau]=0$.  Otherwise, $[\sigma]\star [\tau] = \pm\dfrac{(\mdeg \sigma)(\mdeg \tau)}{\mdeg(\sigma\cup \tau)}[\sigma\cup \tau]$.

  If $[\sigma\cup \tau]\not\in \mathcal{I}_{A}$, then $[\sigma\cup\tau]\neq 0$ in $\mathbb{G}_{A}=\dfrac{\mathbb{T}_{I}}{\mathcal{I}_{A}}$.    Setting $f=\dfrac{(\mdeg \sigma)(\mdeg \tau)}{\mdeg(\sigma\cup\tau)}$, it follows (since $\mathbb{G}_{A}$ is free) that $[\sigma]\star[\tau]=f[\sigma\cup\tau]$ is also nonzero in $\mathbb{G}_{A}$, contradicting that $[\sigma]\star[\tau]\in \mathcal{I}_{A}$.  We conclude $[\sigma\cup \tau]\in \mathcal{I}_{A}$, and write:
  \[
  [\sigma\cup \tau] = \sum_{\rho_{i}\in A^{+}} c_{i}\nu_{i}[\rho_{i}] + \sum_{\rho_{j}\in A^{+}} c_{j}\nu_{j}\partial [\rho_{j}]
  \]

It follows that all $[\rho_{i}]$ with nonzero coefficient on the right-hand side have multidegree dividing $\mdeg[\sigma\cup\tau]$, which in turn divides $m$.  Consequently, all such $\rho$ appear in $(A_{\leq m})^{+}$.  We conclude that $[\sigma\cup\tau]\in \mathcal{I}_{A_{\leq m}}$, as required.
\end{proof}

Sufficient conditions for an ideal to be Morse-DG are surprisingly hard to come by.  The only general condition we are able to articulate is that Morse-closed ideals, defined in the next section, are Morse-DG.  In the remainder of the section, we classify the Morse-DG trees.

\begin{theorem}\label{t:classifyDGTrees}
  Let $T$ be a tree and $I$ its edge ideal.  Then $I$ is Morse-DG if and only if the diameter of $T$ is at most four.
\end{theorem}

Theorem \ref{t:classifyDGTrees} is a very mild variant of \cite{GMPR}*{Theorem 6.1}.  It allows for a streamlining of the original proof, which required ad-hoc arguments in the case of trees with diameter four.

The proof of Theorem \ref{t:classifyDGTrees} requires a great deal of notation and several intermediate results.

\begin{corollary}\label{c:largeDiameterNotDGMorse}  Let $T$ be a tree with diameter at least five.  Then the edge ideal of $T$ is not Morse-DG.
\end{corollary}

\begin{proof}  Let $I$ be the edge ideal of $T$.  By assumption, $T$ contains an induced subgraph $H$ isomorphic to $P_{6}$.  Let $J$ be the edge ideal of $H$, and $m$ the least common multiple of its edges.  Observe that $J=I_{\leq m}$.  By Example \ref{e:P6NotDGMorse}, $J$ is not Morse-DG.  By Lemma \ref{l:DGMorseMinors}, $I$ is not Morse-DG.
\end{proof}

Theorem \ref{t:classifyDGTrees} will now follow if we can show that all trees of diameter four are Morse-DG.  The study of such trees requires some notation, which we fix for the rest of the section.

\begin{notation}\label{n:4TreeNotation}  (\textbf{Notation for trees of diameter four.})  Let $T$ be a tree with diameter four.  Choose a path of length four, $v_{1}-v_{2}-v_{3}-v_{4}-v_{5}$, and set the \emph{root} $r$ of $T$ equal to the middle vertex $v_{3}$.  (One may show that $r$ does not depend on the choice of path.)  We refer to the neighbors of $r$ as \emph{branches}, and denote them as $b_{i}$ for integers $i$.  Every vertex of $T$ that is not the root or a branch is adjacent to a unique branch; we refer to these vertices as \emph{leaves}, and denote the leaves adjacent to $b_{i}$ as $\ell_{i,j}$ for natural numbers $j$.

  All edges of $T$ either connect the root to a branch, or connect a branch to a leaf.  We abuse notation by referring to edges of the form $rb_{i}$ as \emph{branches}, and to edges of the form $b_{i}\ell_{i,j}$ as \emph{leaves}.

\end{notation}

\begin{construction}\label{c:4TreeMatching}  Let $T$ be a tree of diameter four, and rename its vertices and edges if necessary according to Notation \ref{n:4TreeNotation}.  For every multidegree $m$ in the lcm lattice of $I_{T}$, we will construct a collection of arrows $A_{m}$ among the Taylor symbols with multidegree $m$.  The union of these $A_{m}$ will form a matching $A$, which we show in Proposition \ref{p:4TreeIsMorse} below to be a Morse matching that induces the minimal resolution of $I_T$. (In fact, $A$ is a Barile-Macchia matching; see \cite{ChauKara} for details.)

  If $m$ is divisible by at most one branch edge, then there is a unique Taylor symbol of multidegree $m$ (namely, the collection of all edges dividing $m$), so $A_{m}$ is empty.

  Likewise, if $m$ is divisible by no leaves, then $A_{m}$ is empty.

  Otherwise, let $b_{i_{m}}\ell_{i_{m},j_{m}}$ be lexicographically maximal among leaves dividing $m$.  (That is, if $b_{i'}\ell_{i',j'}$ is another leaf dividing $m$, then either $i'<i_{m}$ or $i'=i_{m}$ and $j'<j_{m}$.)
  Let $A_{m}$ be the set of all arrows of the form $(\tau\cup \{rb_{i_{m}}\}\to \tau)$, ranging over Taylor symbols $\tau$ with multidegree $m$ that don't contain the branch $rb_{i_{m}}$.

  Finally, put the matching $A$ equal to the union, over all multidegrees $m$, of $A_{m}$.
\end{construction}

\begin{example}

    Consider the graph below.

    \begin{figure}[hbt!]
    \centering
    \begin{tikzpicture}[scale=0.75,fill=white,radius=10pt]
        \coordinate (r)   at ( 0, 0);
        \coordinate (b1)  at ( 2, 1.5);
        \coordinate (b2)  at ( 2, 0);
        \coordinate (b3)  at ( 2,-1.5);
        \coordinate (l11) at ( 4, 2.25);
        \coordinate (l12) at ( 4, 0.75);
        \coordinate (l21) at ( 4,-0.75);

        \draw (r)  --node[auto]             {$1$} (b1);
        \draw (r)  --node[auto,pos=0.6]     {$2$} (b2);
        \draw (r)  --node[auto,swap]        {$3$} (b3);
        \draw (b1) --node[auto,pos=0.6]     {$4$} (l11);
        \draw (b1) --node[auto,swap,pos=0.6]{$5$} (l12);
        \draw (b2) --node[auto,swap,pos=0.6]{$6$} (l21);

      \filldraw (r)   circle[radius=8pt]  node{$r$};
      \filldraw (b1)  circle              node{$b_1$};
      \filldraw (b2)  circle              node{$b_2$};
      \filldraw (b3)  circle              node{$b_3$};
      \filldraw (l11) circle[radius=12pt] node{$\ell_{11}$};
      \filldraw (l12) circle[radius=12pt] node{$\ell_{12}$};
      \filldraw (l21) circle[radius=12pt] node{$\ell_{21}$};
    \end{tikzpicture}
    \caption{A tree of diameter four.}
  \end{figure}
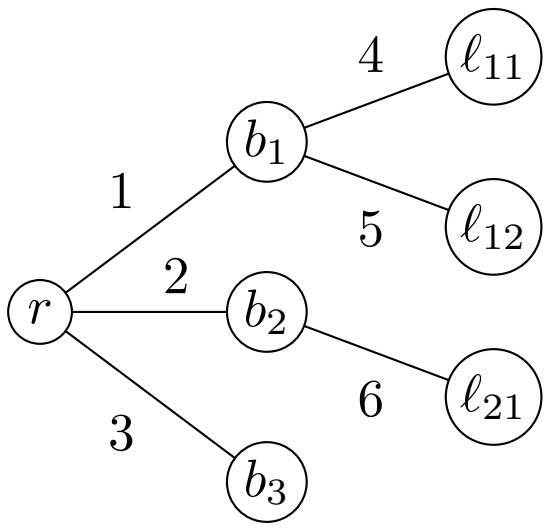

    The edge ideal is generated by the six edges.

    According to Construction \ref{c:4TreeMatching}, $A_{m}$ is nontrivial only for multidegrees $m$ divisible by $r$, at least two of the three $b_{i}$, and at least  one $\ell_{i,j}$.  (For $m$ to be in the lcm lattice, it must also be the case that $b_{i}$ divides $m$ whenever $\ell_{i,j}$ does.)

    Consider first $m=rb_{1}b_{3}\ell_{11}\ell_{12}=\mdeg \sigma_{1345}=\mdeg \sigma_{345}$. The leaf $b_{1}\ell_{12}$ is lexicographically maximal for this multidegree, so $i_{m}=1$ and $A_{m}$ consists of all arrows in multidegree $m$ deleting the branch edge $rb_{1}$ from Taylor symbols of multidegree $m$.  That is, $A_{m}=\{(\sigma_{1345}\to \sigma_{345})\}$.

    Repeating this analysis for all multidegrees in the lcm lattice, the matching $A$ produced by  Construction~\ref{c:4TreeMatching} is
    \begin{multline*}
        \{\sigma_{123456}\to \sigma_{13456}, \quad \sigma_{12345}\to \sigma_{2345}, \quad \sigma_{12346}\to \sigma_{1346}, \quad \sigma_{12356}\to \sigma_{1356},\\
        \quad \sigma_{12456}\to \sigma_{1456}, \quad \sigma_{23456}\to \sigma_{3456}, \quad \sigma_{1234}\to \sigma_{234},\quad \sigma_{1235}\to \sigma_{235}, \\
        \quad \sigma_{1236}\to \sigma_{136}, \quad \sigma_{1245}\to \sigma_{245}, \quad \sigma_{1246}\to \sigma_{146}, \quad \sigma_{1256}\to \sigma_{156}, \\
        \quad \sigma_{1345}\to \sigma_{345}, \quad \sigma_{2346}\to \sigma_{346}, \quad \sigma_{2356}\to \sigma_{356}, \quad \sigma_{124}\to \sigma_{24},\\
        \quad \sigma_{125}\to \sigma_{25}, \quad \sigma_{126}\to \sigma_{16}, \quad \sigma_{134}\to \sigma_{34}, \quad \sigma_{135}\to \sigma_{35}, \quad \sigma_{236}\to \sigma_{36}
        \}.
    \end{multline*}
\end{example}

\begin{lemma}\label{l:4TreeLastLeaf}  Let $T$ be a tree of diameter four, and adopt Notation \ref{n:4TreeNotation}.  Let $A$ be the matching defined in Construction \ref{c:4TreeMatching}.  Suppose $\sigma\in A^{+}$, and let $i$ be maximal such that a leaf of the form $b_{i}\ell_{i,j}$ is contained in $\sigma$.  Then the branch edge $rb_{i}$ is also contained in $\sigma$.  Equivalently, let $m$ be the multidegree of $\sigma$, and suppose that $i$ is maximal such that some $\ell_{i,j}$ divides $m$.  Then $rb_{i}$ is contained in $\sigma$.
\end{lemma}

\begin{proof}
  By construction, we have $i_{m}=i$.  Thus every arrow of multidegree $m$ involves the deletion of $rb_{i}$.  Since $\sigma\in A^{+}$, we must have $rb_{i}\in \sigma$.
\end{proof}

\begin{corollary}\label{c:4TreeDeleteFromLastBranch}
  Let $T$ be a tree of diameter four, and adopt Notation \ref{n:4TreeNotation}.  Let $A$ be the matching defined in Construction \ref{c:4TreeMatching}.  Suppose $A_{m}$ contains an arrow $(\sigma\cup \{rb_{i_{m}}\}\to \sigma)$.  Then $m$ is not divisible by any leaf of the form $\ell_{i',j'}$ with $i'>i_m$.
\end{corollary}

\begin{proposition}\label{p:4TreeIsMorse}  Let $T$ be a tree of diameter four, and adopt Notation \ref{n:4TreeNotation}.  Let $A$ be the matching defined in Construction \ref{c:4TreeMatching}.  Then $A$ is a complete Morse matching.
\end{proposition}

\begin{proof}  By construction, $A$ is a homogeneous matching.  To see that $A$ is acyclic, recall from Definition \ref{d:MorseDiGraph} that $E$ is the set of directed edges in the Hasse diagram of $\mathbb{T}$, and $A^{*}$ is the set of reverses of the directed edges in $A$.  Now suppose $\tau_{1}\to \tau_{2}\to \dots \to \tau_{s}=\tau_{1}$ is a directed cycle in the multidegree $m$ part of $(E\smallsetminus A)\cup A^{*}$, with directed edges from $A^{*}$ increasing cardinality and other directed edges decreasing cardinality.  We may assume without loss that $\tau_{1}$ has minimal cardinality among the Taylor symbols in the cycle.  By construction, $\tau_{2}$ contains the branch $rb_{i_{m}}$ and $\tau_{1}$ does not.  In general, $\tau_{t}$ must contain $rb_{i_{m}}$ for $t>2$:  Inductively, $\tau_{t-1}$ contains $rb_{i_m}$.  If the edge from $\tau_{t-1}$ to $\tau_{t}$ is not in $A^{*}$, then $\tau_{t}$ is obtained from $\tau_{t-1}$ by removing some generator other than $rb_{i_{m}}$; if it is in $A^{*}$, then $\tau_{t}$ is obtained by adding $rb_{i_{m}}$ (which is nonsensical, since $\tau_{t-1}$ already contains $rb_{i_{m}}$).  Consequently, $\tau_{1}=\tau_{s}$ contains $rb_{i_{m}}$, a contradiction.  We conclude that $A$ is a Morse matching.

  To see that $A$ is complete, we will show that, in every multidegree $m$, at most one Taylor symbol lies outside of $A$.  If $A_{m}$ is empty (i.e., $m$ is not divisible by $r$, is divisible by at most one branch, or is not divisible by any leaf), this is immediate.
  Now let $\sigma$ be a Taylor symbol of multidegree $m$, and suppose that $\sigma$ is not contained in any arrow of $A_{m}$.  We will show that $\sigma$ is the unique such Taylor symbol.  Observe that $rb_{i_{m}}\in\sigma$ (since otherwise the arrow ($\sigma\cup \{rb_{i_{m}}\} \to \sigma$) would be in $A_{m}$).  We claim that $\sigma$ does not contain any other branch:  If $rb_{h}\in \sigma$ for some $h\neq i_{m}$,  then $\sigma\smallsetminus \{rb_{i_{m}}\}$ would contain both $rb_{h}$ and $b_{i_{m}}\ell_{i_{m},j_{m}}$ and so have multidegree $m$; by construction, $\sigma$ would be in the arrow ($\sigma \to \sigma\smallsetminus \{rb_{i_{m}}\}$).  We conclude that $\sigma$ is equal to the union of $rb_{i_{m}}$ with the set of leaves dividing $m$.  In particular, $\sigma$ is unique, as required.

  We have now shown that, for every $m$, there is at most one Taylor symbol of multidegree $m$ not contained in any arrow of $A$.  It follows that the induced Morse resolution $\dfrac{\mathbb{T}}{\mathcal{I}_{A}}$ has at most one generator in every multidegree, and thus cannot contain a trivial subcomplex.  That is, the induced Morse resolution is minimal as~desired.
\end{proof}

\begin{lemma}\label{l:4TreeBase}  Let $T$ be a tree of diameter four, and let $A$ be as in Construction \ref{c:4TreeMatching}.  Suppose $\sigma\in A^{+}$ has multidegree $m$, and set $i=i_{m}$ and $j=j_{m}$.  Write $\sigma=\{rb_{i},b_{i}\ell_{i,j}\}\cup \tau$.    Let $\rho$ be a Taylor symbol, and suppose that, for all $b_{i'}\ell_{i',j'}\in \rho$ we have $i'\leq i+1$.  Then $\sigma \cup \rho \in \mathcal{I}_{A}$.
\end{lemma}
\begin{proof}  Assume without loss of generality that $\sigma\cap\rho=\varnothing$.  We consider four cases, depending on whether $\rho$ contains $rb_{i+1}$ and whether $\rho$ contains any leaf of the form $b_{i+1}\ell_{i+1,j'}$

  If $\rho$ contains neither $rb_{i+1}$ nor any $b_{i+1}\ell_{i+1,j'}$, then $A$ contains the arrow $(\sigma\cup\rho\to \sigma\cup\rho\smallsetminus rb_{i})$, so that $\sigma\cup\rho\in A^{+}$ and consequently $\sigma\star\rho\in \mathcal{I}_{A}$.

  If $\rho$ contains $rb_{i+1}$ but no leaf of the form $b_{i+1}\ell_{i+1,j'}$, then by assumption $\rho$ contains no leaves of the form $b_{i'}\ell_{i',j'}$ with $i'>i$.  Meanwhile, by Construction \ref{c:4TreeMatching}, $\sigma$ also contains no leaves of the form $b_{i'}\ell_{i',j'}$ with $i'>i$.  Thus, setting $\mu=\mdeg(\sigma\cup \rho)$, we have $i_{\mu}=i$.  Consequently, $A$ contains the arrow $(\sigma\cup\rho \to \sigma\cup \rho\smallsetminus rb_{i})$.  In particular, $\sigma\cup \rho\in A^{+}$.

  If $\rho$ contains both $rb_{i+1}$ and some $b_{i+1}\ell_{i+1,j'}$, then choose $j'$ maximal.  Setting $\mu=\mdeg(\sigma\cup \rho)$, we claim that $i_{\mu}=i+1$:  Indeed, no variable of the form $\ell_{i'',j''}$ with $i''>i+1$ divides either $\mdeg(\sigma)$ (by Corollary \ref{c:4TreeDeleteFromLastBranch}) or $\mdeg(\rho)$ (by assumption).  Consequently, $A$ contains the arrow $(\sigma\cup \rho \to \sigma\cup \rho\smallsetminus rb_{i+1})$. In particular, $\sigma\cup \rho\in A^{+}$.

  Finally, suppose $\rho$ contains some $b_{i+1}\ell_{i+1,j}$ but not $rb_{i+1}$.  If $rb_{i+1}\in\sigma$, then, setting $\mu=\mdeg(\sigma\cup \rho)$, we have $i_{\mu}=i+1$ as above.  Now $A$ contains the arrow $(\sigma\cup \rho\to \sigma\cup\rho\smallsetminus rb_{i+1})$, so $\sigma\cup\rho\in A^{+}$.

  Otherwise, $rb_{i+1}\not\in\sigma$, and $A$ contains the arrow $(\sigma\cup \rho\cup rb_{i+1}\to \sigma\cup \rho)$, so that $\sigma\cup\rho\cup rb_{i+1}\in A^{+}$.  Now, letting $j$ be maximal such that $\rho$ contains $b_{i+1}\ell_{i+1,j}$, we have
  \begin{multline}\label{eq:inductionBase}
  \partial([\sigma\cup\rho\cup rb_{i+1}])=\pm [\sigma\cup\rho] \quad\pm \ell_{i+1,j}[\sigma\cup\rho\cup rb_{i+1}\smallsetminus b_{i+1}\ell_{i+1,j}] \\+ \sum_{g} \pm \frac{\mu}{\mdeg(\sigma\cup\rho\cup rb_{i+1}\smallsetminus g)}[\sigma\cup\rho\cup rb_{i+1}\smallsetminus g].
  \end{multline}

  Every Taylor symbol in the summation at the end is contained in $A^{+}$ because $A$ contains an arrow deleting $rb_{i+1}$.  Meanwhile, we claim that $\sigma\cup\rho\cup rb_{i+1}\smallsetminus b_{i+1}\ell_{i+1,j}$ is also contained in $A^{+}$:  Indeed, if $\rho$ contains $b_{i+1}\ell_{i+1,j'}$ for some $j'\neq j$, then $A$ contains an arrow deleting $rb_{i+1}$ from this symbol.  If not, then $A$ contains an arrow deleting $rb_{i}$.
  We conclude that, since every other term in Equation \ref{eq:inductionBase} is contained in $\mathcal{I}_{A}$, $\sigma\cup \rho$ is contained in $\mathcal{I}_{A}$ as desired.
\end{proof}

\begin{proposition}\label{p:4TreeInduction}
Let $T$ be a tree of diameter four, and let $A$ be as in Construction \ref{c:4TreeMatching}.  Suppose $\sigma\in A^{+}$, and let $\rho$ be a Taylor symbol.  Then $\sigma\star \rho \in \mathcal{I}_{A}$.
\end{proposition}

\begin{proof}  If $\sigma\cap\rho\neq \varnothing$, then $\sigma\star\rho=0$, so we may assume without loss of generality that $\sigma$ and $\rho$ are disjoint.  It suffices to show that $\sigma\cup\rho\in \mathcal{I}_{A}$.

  Let $m=\mdeg(\sigma)$ and $\mu=\mdeg(\sigma\cup \rho)$.  Put $i=i_{m}$ and $i'=i_{\mu}$.  We proceed by induction on $i'-i$.  The base case, when $i'-i\leq 1$, is Lemma \ref{l:4TreeBase}.

  Assume now that $i'>i$.  If $\sigma\cup \rho$ contains $rb_{i'}$, then $\sigma\cup\rho\in A^{+}$ and the proof is done.  Otherwise, $\sigma\cup \rho$ does not contain $rb_{i'}$, so $A$ contains the arrow $(\sigma\cup\rho\cup rb_{i'} \to \sigma\cup\rho)$.  Letting $j$ be maximal such that $\rho$ contains $b_{i'}\ell_{i',j}$, we have
  \begin{multline}\label{eq:inductiveStep}
    \partial[\sigma\cup\rho\cup rb_{i'}] = \pm [\sigma\cup\rho] \quad \pm \ell_{i',j}[\sigma\cup \rho\cup rb_{i'}\smallsetminus b_{i'}\ell_{i',j}]\\
    +\sum_{g}\pm \frac{\mu}{\mdeg(\sigma\cup\rho\cup rb_{i'}\smallsetminus g)}[\sigma\cup\rho\cup rb_{i'}\smallsetminus g].
  \end{multline}

  Every Taylor symbol in the summation at the end is contained in $A^{+}$, since $A$ contains an arrow deleting $rb_{i'}$.  We claim that $[\sigma\cup\rho\cup rb_{i'}\smallsetminus b_{i'}\ell_{i',j}]$ is contained in $\mathcal{I}_{A}$:  If $\sigma\cup\rho$ contains another leaf of the form $b_{i'}\ell_{i',j'}$ for $j'\neq j$, then $A$ contains an arrow deleting $rb_{i'}$ from $\sigma\cup\rho\cup rb_{i'}\smallsetminus b_{i'}\ell_{i',j}$, so $[\sigma\cup\rho\cup rb_{i'}\smallsetminus b_{i'}\ell_{i',j}]\in A^{+}$.  If not, let $\nu=\mdeg(\sigma\cup\rho\cup rb_{i'}\smallsetminus b_{i'}\ell_{i',j})$ and observe that $i_{\nu}\lneqq i'$.  By induction, it follows that $[\sigma\cup\rho\cup rb_{i'}\smallsetminus b_{i'}\ell_{i',j}]\in \mathcal{I}_{A}$.

  We have shown that every term of Equation \ref{eq:inductiveStep} except $[\sigma\cup \rho]$ is contained in $\mathcal{I}_{A}$.  We conclude that $[\sigma\cup\rho]\in \mathcal{I}_{A}$, as desired.
\end{proof}

\begin{corollary}\label{c:4TreeIsDGMorse}
  Let $T$ be a tree of diameter four.  Then $T$ is Morse-DG.
\end{corollary}

\begin{proof}[Proof of Theorem \ref{t:classifyDGTrees}]
  Let $I$ be the edge ideal of $T$.
  If $T$ has diameter greater than four, then by Corollary \ref{c:largeDiameterNotDGMorse}, $I$ is not Morse-DG.
  If $T$ has diameter at most four, we may increase its diameter to four if necessary by adding vertices and edges.  Let $T'$ be the resulting tree, and let $I'$ be its edge ideal.   Then, setting $m$ equal to the product of vertices of $T$, we have $I=I'_{\leq m}$.  By Corollary~\ref{c:4TreeIsDGMorse}, $I'$ is Morse-DG.  Thus, by Lemma \ref{l:DGMorseMinors}, $I$ is Morse-DG as well.
\end{proof}

\section{Morse-closed Matchings}\label{s:MorseClosed}

One of the fundamental difficulties in studying DG-resolutions is that we lack good techniques for recognizing when a minimal resolution is DG.  Even in the context of Theorem \ref{t:MorseDGIsDG}, there is a shortage of techniques for determining whether $\mathcal{I}_{A}$ is in fact a DG-ideal.

One of the very few methods we're aware of, which appears in both \cite{GMPR}*{Theorem 2.26} and \cite{CCMT}*{Theorem 4.2}, is to require an extra condition of the Morse matching $A$.  We formalize that condition here; our goal for the rest of the paper is to study when it holds.

\begin{definition}
  Let $A$ be a Morse matching for $I$.  We say that $A$ is \emph{Morse-closed} if $A^{+}$ is closed under taking supersets.  That is, for every $e\in A$, write $e=(\rho\cup \{j\}\rightarrow \rho)$.  $A$ is Morse-closed if, for every $i\neq j$, there exists an $\ell$ such that $(\rho\cup\{i,j\}\rightarrow \rho\cup\{i,j\}\smallsetminus\{\ell\})\in A$.

  We say that $I$ is \emph{Morse-closed} if there exists a complete Morse-closed Morse matching for $I$.
\end{definition}

\begin{proposition}\label{prop:Morse-closed-implies-DG}
  Suppose that $I$ is Morse-closed.  Then $I$ has a minimal DG-resolution.
\end{proposition}

\begin{proof}
  By assumption, there exists a complete Morse-closed Morse matching $A$.  We will show that $\mathbb{G}=\dfrac{\mathbb{T}}{\mathcal{I}_{A}}$ is a DG-resolution.

  It suffices to verify that, in Construction \ref{c:MorseResolution}, the trivial complex $\mathcal{I}_{A}$ is a DG-ideal.  By construction, $\mathcal{I}_{A}$ is closed under addition, additive inverses, the action of $S$, and the action of $\partial$.  Thus it suffices to show that $\mathcal{I}_{A}$ is absorptive under $\star$.

  First, fix a subset $\tau\subset \{1,\dots, s\}$ such that $\tau\in A^{+}$, and an arbitrary subset $\sigma$.  If $\tau\cap\sigma\neq \varnothing$, then $[\tau]\star[\sigma]=0\in \mathcal{I}_{A}$.  Otherwise, $\tau\cup\sigma \in A^{+}$ since $A$ is Morse-closed, so $[\tau\cup \sigma]\in \mathcal{I}_{A}$ and $[\tau]\star[\sigma]=\dfrac{\mdeg[\tau]\mdeg[\sigma]}{\mdeg[\tau\cup\sigma]}[\tau\cup\sigma]\in \mathcal{I}_{A}$ as required.

  Now, let $f$ be an arbitrary element of $\mathcal{I}_{A}$, and write $f=\sum_{e}(a_{e}[\tau_{e}] + b_{e}\partial[\tau_{e}])$.  Then, for any $\sigma$, $f\star [\sigma] = \sum_{e}(a_{e}[\tau_{e}]\star [\sigma] + b_{e}(\partial([\tau_{e}]\star[\sigma]) \pm [\tau_{e}]\star\partial[\sigma])$; each summand is in $\mathcal{I}_{A}$, so $f\star[\sigma]$ must be in $\mathcal{I}_{A}$ as well.
\end{proof}

\begin{remark}
    For a Morse matching $A$ to induce a DG-resolution, the Morse-closed condition is sufficient but not necessary. Recall the matching on the $E_{6}$ graph in Example~\ref{e:DGMorse}. We have $\sigma_{125}\in A^+$ but $\sigma_{125}\star\sigma_{4} = -\sigma_{1245}\notin A^+$. In particular, the matching $A$ in this example is not Morse-closed. In fact, we shall see in Proposition \ref{p:E5} that the edge ideal of the $E_{6}$ graph is not Morse-closed.
\end{remark}

We can identify a few classes of Morse-closed ideals.

\begin{theorem}\label{t:4gens}
  Every monomial ideal with at most four generators is Morse-closed.
\end{theorem}
\begin{proof}
  By \cite{FFGY}*{Theorem 4.5}, every ideal with four generators has a Morse matching $A$ which induces the minimal resolution.  Observe that $A^{+}$ cannot contain a two-generator set:  If it did, $A$ would contain an edge $(\{f,g\}\to \{f\})$ satisfying $\lcm(f,g)=f$ and $f$ would not be a minimal generator.

  Write $I=(f_{1},f_{2},f_{3},f_{4})$.  If $I$ is not Morse-closed, we conclude that, without loss of generality, $A^{+}$ contains $\{f_{1},f_{2},f_{3}\}$ but not $\{f_{1},f_{2},f_{3},f_{4}\}$.  It follows that (without loss) $\lcm(f_{1},f_{2})=\lcm(f_{1},f_{2},f_{3})$, so $\lcm(f_{1},f_{2},f_{4})=\lcm(f_{1},f_{2},f_{3},f_{4})$.  Consequently, $[f_{1},f_{2},f_{3},f_{4}]\in \mathcal{I}_{A}$; since $A$ contains no sets of cardinality five, we conclude that $\{f_{1},f_{2},f_{3},f_{4}\}\in A^{+}$.
\end{proof}

\begin{definition}\label{d:dominance}
  Let $I=(g_{1},\dots, g_{s})$ be a monomial ideal, and write $g_{i}=\prod x_{j}^{e_{i,j}}$.  We say that $g_{i}$ is a \emph{dominant} generator for $I$ if there exists some variable $x_{j}$ such that $e_{i,j}>e_{i',j}$ for all $i'\neq i$.

  We say that $I$ is a \emph{dominant} ideal if every generator is dominant, and \emph{$1$-semi-dominant} if all but one generator is dominant.  More generally, $I$ is \emph{$t$-semi-dominant} if all but $t$ generators are dominant.
\end{definition}

The language of dominance was developed by Alesandroni, who in \cite{AlesandroniDominance} proved the following:

\begin{theorem}[Alesandroni]\label{t:dominance}
  Let $I$ be a monomial ideal.  Then:
  \begin{enumerate}
  \item If $I$ is dominant, then $I$ is minimally resolved by the Taylor resolution.
  \item If $I$ is $1$-semi-dominant, then $I$ is minimally resolved by the Scarf complex, which is the sub-complex of the Taylor resolution generated by all $[\sigma]$ such that $\mdeg(\sigma)$ is unique.
  \item If $I$ is $2$-semi-dominant, then every maximal Morse matching is complete.

  \end{enumerate}
\end{theorem}

\begin{proposition}\label{p:semiDominantMorseClosed}
  If $I$ is dominant or $1$-semi-dominant, then $I$ is Morse-closed.
\end{proposition}
\begin{proof}
  If $I$ is dominant, then the Taylor resolution is minimal, so we may take $A$ to be the empty matching.

  If $I$ is $1$-semi-dominant, write $I=(f_{1},\dots, f_{s},g)$ so that all $f_{i}$ are dominant monomials.  Let $A=\{(\sigma\cup \{g\}\to \sigma):\lcm(\sigma,g)=\lcm(\sigma)\}$.  By the dominance assumption, two sets of generators $\sigma$ and $\tau$ have the same least common multiple only if $\sigma\cap \{f_{1},\dots, f_{s}\}=\tau\cap\{f_{1},\dots, f_{s}\}$.  Thus $A$ consists of all pairs of sets with the same multidegree, so $\frac{\mathbb{T}}{\mathcal{I}_{A}}$ is isomorphic to the Scarf complex, and in particular is minimal.  It remains to verify that $A^{+}$ is closed under taking supersets.  To that end, suppose that $\sigma\cup \{g\}\in A^{+}$ and let $f_{i}\not\in \sigma$.  Then we have $\lcm(\sigma,f_{i},g)=\lcm(\lcm(\sigma,g),f_{i})=\lcm(\sigma,f_{i})$, so that $\sigma\cup\{f_{i}\}\cup \{g\}\in A^{+}$ as desired.
\end{proof}

\begin{example}\label{e:2SemiDominantNotMorseClosed}
  Let $I=(a^{2},ab,b^{2}c^{2},cd,d^{2})$.  Then $I$ is Scarf and $2$-semidominant, but, as Katth\"an shows in \cite{Katthan}*{Theorem 5.1}, is not DG.  In particular, this ideal is not Morse-closed.

  Consequently, Proposition \ref{p:semiDominantMorseClosed} cannot be extended to either $2$-semidominant ideals or to Scarf ideals.
\end{example}

In general, clean conditions for Morse-closedness seem hard to come by.  We show in the next result that Morse-closedness localizes, and follow up with a partial converse.  Lemma \ref{l:IandmI} is another sufficient condition for Morse-closedness.  Then Lemmas \ref{l:MorseClosedTuple} and \ref{l:MorseElement} provide some necessary conditions.  Lemmas \ref{l:MorseClosedPlusDominant} and \ref{l:MorseElement} seem very technical, but we will need them in \S 6.

\begin{proposition}\label{p:restrictMultidegree}
  Let $I=(f_{1},\dots, f_{s})$ be a Morse-closed monomial ideal and $m$ a multidegree.  Let $I_{\leq m}=(f_{i}:f_{i} \text{ divides }m)$ be the restriction of $I$ to multidegrees less than $m$.  Then $I_{\leq m}$ is also Morse-closed.
\end{proposition}
\begin{proof}
  Let $A$ be a Morse-closed Morse matching on $I$, and let $A_{\leq m}$ be the collection of arrows in $A$ whose vertices have multidegree dividing $m$.  (Since $A$ is a matching, both endpoints of every arrow have the same multidegree, so this is unambiguous.)

  Let $\mathbb{T}$ be the Taylor resolution of $I$, and $\mathcal{I}_{A}$ be the trivial complex arising from $A$, so that $\frac{\mathbb{T}}{\mathcal{I}_{A}}$ is the minimal resolution of $I$.  Setting $\mathbb{T}_{\leq m}$ equal to the subcomplex of $\mathbb{T}$ generated by symbols of multidegree dividing $m$, and similarly for $(\mathcal{I}_{A})_{\leq m}$, we see that, for every multidegree $\mu$ dividing $m$, the complexes of $k$-vector spaces $(\frac{\mathbb{T}_{\leq m}}{(\mathcal{I}_{A})_{\leq m}})_{\mu}$ and $(\frac{\mathbb{T}}{\mathcal{I}_{A}})_{\mu}$ are equal.  It follows that $\frac{\mathbb{T}_{\leq m}}{(\mathcal{I}_{A})_{\leq m}}$  minimally resolves $I_{\leq m}$.

  By construction, $(A_{\leq m})^{+}$ is closed under taking supersets (within the generators of $I_{\leq m}$).

  We conclude that $A_{\leq m}$ is a Morse-closed Morse matching for $I_{\leq m}$.
\end{proof}

\begin{lemma}\label{l:MorseClosedPlusDominant} Let $J=(g_{1},\dots, g_{s})$ and $I=(J,f)$.  Suppose $f$ is dominant for $I$.  Suppose further that, for all subsets $U,V\subset \{g_{1},\dots, g_{s}\}$, we have that $\lcm(f,U)=\lcm(f,V)$ if and only if $\lcm(U)=\lcm(V)$.  (Equivalently, suppose that the lcm lattices of $J$ and of $(J:f)$ are isomorphic.)
  Then $I$ is Morse-closed if and only if $J$ is Morse-closed.
\end{lemma}
\begin{proof}
Set $m=\lcm(g_{i})$.  Since $f$ is dominant, we have $J=I_{\leq m}$.

  Suppose first that $I$ is Morse-closed.  Then $J$ is also Morse-closed by Proposition \ref{p:restrictMultidegree}.

  Conversely, suppose that $J$ has Morse-closed Morse matching $A=\{(\sigma_{i}^{+}\rightarrow \sigma_{i}^{-})\}$.  Then we claim that $B=\{((\sigma_{i}^{+}\cup \{f\})\rightarrow (\sigma_{i}^{-}\cup \{f\}))\}\cup A$ is a Morse-closed Morse matching for $I$.
    The conditions of interest to check are that $B$ is acyclic and that the induced Morse resolution is minimal.  For acyclicity, observe that any directed cycle in $(E_{I}\smallsetminus B)\cup B^{*}$ must be contained within a single multidegree (since edges of $B$ fix the multidegree and edges of $E$ are weakly decreasing); removing $f$ from all vertices if necessary yields a cycle in $(E_{J}\smallsetminus A)\cup A^{*}$, which cannot exist by assumption.

    For minimality, fix a multidegree $\mu$ in the lcm lattice of $I$.  It suffices to show that, if $\nu$ is the corresponding multidegree in the lcm lattice of $J$, the Betti numbers with multidegree $\mu$ for $I$ are equal to those with multidegree $\nu$ for $J$.  Then, since the basis for the induced resolution of $I$ is given by the uncancelled Taylor symbols of multidegree $\mu$, and these are in bijection with the basis for the minimal resolution of $J$, it follows that the induced resolution must be minimal.  We make this argument precise as follows.  Fix a multidegree $\mu$ in the lcm lattice of $I$.  If $f$ does not divide $\mu$, then $I_{\leq \mu}=J_{\leq \mu}$ and there is nothing to prove.  Otherwise, we may assume without loss of generality that $\mu=\lcm(f,g_{1},\dots, g_{s})$.  Set $\nu=\lcm(g_{1},\dots, g_{s})$.  For any $j$, a basis for  $\Tor_{j-1,\nu}(S/J)$ is given by the symbols $[g_{i_{1}},\dots, g_{i_{j-1}}]$ with $\lcm(g_{i_{1}},\dots, g_{i_{j-1}})=\nu$  which are not contained in any edge of $A$.  These symbols are in bijection (via inclusion of $f$) with the symbols of the form  $[f,g_{i_{1}},\dots, g_{i_{j-1}}]$ such that $\lcm(f,g_{i_{1}},\dots, g_{i_{j-1}})=\mu$ and which are not contained in any edge of $B$.  Since the latter collection is the (multidegree $\mu$) generators of the $j^{\text{th}}$ term in the induced resolution of $I$ from $B$, we know they span $\Tor_{j,\mu}(S/I)$.  To show that they form a basis (and thus that the resolution is minimal), it suffices to show that $\Tor_{j,\mu}(S/I)\cong \Tor_{j-1,\nu}(S/J)$.  The long exact sequence arising from the mapping cone
    \[0\to \dfrac{S}{(J:f)}[f^{-1}]\to \dfrac{S}{J}\to \dfrac{S}{I}\to 0\]
    yields the isomorphism $0\to \Tor_{j,\mu}(S/I)\to \Tor_{j-1,\frac{\mu}{f}}(S/(J:f))\to 0$ (because $\mu$ is not in the lcm lattice of $J$, $\Tor(S/J)$ vanishes in multidegree $\mu$).  By assumption, $\Tor_{j-1,\nu}(S/J)\cong \Tor_{j-1,\frac{\mu}{f}}(S/(J:f))$, completing the proof.
\end{proof}

\begin{lemma}\label{l:IandmI}
    Let $I$ be a monomial ideal and $m$ a monomial. Then $mI$ is Morse-closed if and only if $I$ is Morse-closed.
\end{lemma}

\begin{proof}
  The lcm lattices of $I$ and $mI$ are isomorphic (via multiplication by $m$).  It follows that $A$ is a Morse matching for $I$ if and only if $mA$ is a Morse matching for $mI$.  Furthermore, $(mA)^{+}=m(A^{+})$, so $A$ is Morse-closed if and only if $mA$ is Morse-closed.
\end{proof}

It is similarly difficult to identify clean necessary conditions for ideals to be Morse-closed.  The following technical conditions will be useful later in the paper.

\begin{lemma}\label{l:MorseClosedTuple}
  Let $I$ be a Morse-closed ideal with Morse-closed matching $A$, and assume $\sigma\in A^{+}$.  Then $\sigma$ contains a non-dominant generator.
\end{lemma}
\begin{proof}
  Suppose not.  Then all subsets of $\sigma$ have distinct $\lcm$, and in particular all proper subsets of $\sigma$ have distinct $\lcm$ from $\sigma$, contradicting the homogeneity of $A$.
\end{proof}

\begin{lemma}\label{l:MorseElement}
  Let $I$ be a Morse-closed ideal with Morse-closed matching $A$.  If $I$ is not dominant, there exists a non-dominant generator $f$ such that every $\sigma\in A^{+}$ contains $f$.
\end{lemma}
\begin{proof}
  Since $I$ is not dominant, its projective dimension is strictly less than the number of generators.  In particular, if $\mathcal{G}(I)$ is the set of all monomial generators, then $A$ contains a directed edge $(\mathcal{G}(I)\rightarrow \mathcal{G}(I)\smallsetminus \{f\})$ for some generator $f$, which cannot be dominant.  We claim that every $\sigma\in A^{+}$ contains $f$.  Suppose not:  then there exists $\sigma\in A^{+}$ with $\sigma\subseteq \mathcal{G}(I)\smallsetminus \{f\}$.
 But $\mathcal{G}(I)\smallsetminus \{f\}\not\in A^{+}$, contradicting the assumption that $A^{+}$ is closed under taking supersets.
\end{proof}

The existence of a generator $f$ as in the statement of Lemma \ref{l:MorseElement} is a very powerful property, but it is easy to misread this Lemma as stating something even more powerful, and tempting to try to strengthen it to include such misreadings.  The next three examples show that the statement of Lemma \ref{l:MorseElement} is sharp (and, hopefully, inoculate the reader against some of our initial misunderstandings).  In these examples, we refer to the generator $f$ as
a \emph{Morse element} for $A$.

\begin{example}\label{e:P5MorseElement}  Let $G=P_{5}=(ab,bc,cd,de)$ be the path graph on five vertices, and $I=I_{G}$.  Then there are two possible complete Morse matchings for $I$, namely
  \[A=\biggl\{(\{ab,bc,cd,de\}\rightarrow \{ab,bc,de\}), (\{ab,bc,cd\}\rightarrow \{ab,cd\}), (\{bc,cd,de\}\rightarrow \{bc,de\})\biggr\}\]
  and
  \[B=\biggl\{(\{ab,bc,cd,de\}\rightarrow \{ab,cd,de\}), (\{ab,bc,cd\}\rightarrow \{ab,cd\}), (\{bc,cd,de\}\rightarrow \{bc,de\})\biggr\}.\]

  In both cases, $f=bc$ and $g=cd$ are Morse elements (although the proof prescribes $f$ for $B$ and $g$ for $A$).  In particular,
  \begin{itemize}
      \item Morse elements need not be unique, and thus need not be the unique non-dominant generator;
      \item Morse-closed ideals need not be $1$-semidominant.
  \end{itemize}
\end{example}

\begin{example}\label{e:C4MorseElement}  Let $G=C_{4}=(ab,bc,cd,da)$ be the $4$-cycle, and $I=I_{G}$.  Then $I$ has eight Morse matchings, corresponding to the orbit of
  \[
  A=\biggl\{(\{ab,bc,cd,da\}\rightarrow \{ab,bc,da\}), (\{ab,bc,cd\}\rightarrow \{ab,cd\}), (\{bc,cd,da\}\rightarrow \{bc,da\})\biggr\}
  \]
  under the action of the dihedral group.  Each generator is a Morse element for four of the matchings, but not the other four. In particular, the Morse element $f$ is associated to the matching rather than the ideal.

  Furthermore, while Example \ref{e:P5MorseElement} showed that $I$ need not be $1$-semidominant, it left open the possibility that the ideal $\hat{I}$ obtained by deleting the Morse element should still be dominant.  But in this case deleting any one generator yields (up to permutation) $I_{P_{3}}=(ab,bc,cd)$, which is not dominant.
\end{example}

\begin{example}\label{e:P6MorseElement} Let $G=P_{6}$ be the path graph on six vertices, and $I=I_{G}=(ab,bc,cd,de,ef)$.  By Example \ref{e:KatthanNotDG} $I$ is not Morse-closed.  However, every non-Scarf multidegree (i.e., every multidegree that occurs as the lcm of more than one subset of the generators) is divisible by $cd$.

  In particular, a generator that divides every non-Scarf multidegree is not necessarily a Morse element, and ideals with such a generator are not necessarily Morse-closed.
\end{example}

\section{Classification of Morse-closed powers of primes}\label{s:classifyPrimes}

In this section, we classify the powers of monomial primes that are Morse-closed.  Monomial primes are all complete intersections and hence dominant, so they are minimally resolved by the Taylor resolution and thus Morse-closed (with the empty Morse matching).  Our main result is that prime powers are essentially never Morse-closed.  This will be useful when we study powers of graphs in Section \ref{s:classifyGraphPowers}.

\begin{proposition}\label{p:heightThreePrimes}
  Let $P=(x_{1},\dots,x_{h})$ be a prime of height $h\geq 3$.  Then $P^{n}$ is Morse-closed if and only if $n=1$.
\end{proposition}

\begin{proof}
  Suppose $n\geq 2$, and observe that the minors
  \[
  P^{n}_{\leq x_{i}^{n}x_{j}^{2}}=(x_{i}^{n}, x_{i}^{n-1}x_{j}, x_{i}^{n-2}x_{j}^{2})
  \]
  are non-dominant, and their respective generating sets have trivial intersection.  Since these multidegrees are not dominant, any complete Morse matching $A$ must have $\{x_{i}^{n}, x_{i}^{n-1}x_{j}, x_{i}^{n-2}x_{j}^{2}\}\in A^{+}$.  Since the sets intersect trivially, it follows from Lemma \ref{l:MorseElement} that $A$ cannot be Morse-closed.  In particular, $P^{n}$ is not Morse-closed.

  On the other hand, $P^{1}$ is dominant so it is minimally resolved by the Taylor resolution.  The empty matching is thus Morse-closed.
\end{proof}

\begin{proposition}\label{p:heightTwoPrimes}
  Let $P=(a,b)$.  Then $P^{n}$ is Morse-closed if and only if $n\leq 4$.
\end{proposition}
\begin{proof}
  If $n\leq 3$, then $P^{n}$ has at most four generators, so $P^{n}$ is Morse-closed by Theorem \ref{t:4gens}.

  If $n\geq 5$, observe that, for $2\leq r\leq n$, the minors
  \[P^{n}_{\leq a^{r}b^{n-r+2}} = \langle a^{r}b^{n-r}, a^{r-1}b^{n-r+1},a^{r-2}b^{n-r+2}\rangle\]
  are non-dominant. Consequently,   any complete Morse matching $A$ must have \[
  T_{r}=\{a^{r}b^{n-r}, a^{r-1}b^{n-r+1}, a^{r-2}b^{n-r+2}\}\in A^{+}\]
  for all such $r$.  Since $T_{2}$ and $T_{5}$ are disjoint, it follows from Lemma \ref{l:MorseElement} that $A$ cannot be Morse-closed.  In particular, $P^{n}$ is not Morse-closed.

  If $n=4$, the above lines of reasoning both fail, because $P^{4}$ has five generators, but the minors $P^{n}_{\leq a^{r}b^{n-r+2}}$ intersect in $a^{2}b^{2}$.  However, one may verify that the matching $A$ consisting of the directed edges
  \begin{align*}
    \{a^4,a^3b,a^2b^2,ab^3,b^4\}&\to \{a^4,a^3b,ab^3,b^4\}, & \{a^4,a^3b,a^2b^2\}&\to \{a^4,a^2b^2\},\\
    \{a^4,a^3b,a^2b^2,ab^3\} &\to \{a^4,a^3b,ab^3\}, &\{a^4,a^2b^2,ab^3\}&\to \{a^4,ab^3\},\\
    \{a^4,a^3b,a^2b^2,b^4\} &\to \{a^4,a^3b,b^4\}, &\{a^4,a^2b^2,b^4\}&\to \{a^4,b^4\},\\
    \{a^4,a^2b^2,ab^3,b^4\} &\to \{a^4,ab^3,b^4\}, &\{a^3b,a^2b^2,ab^3\}&\to \{a^3b,ab^3\},\\
    \{a^3b,a^2b^2,ab^3,b^4\} &\to \{a^3b,ab^3,b^4\}, &\{a^3b,a^2b^2,b^4\}&\to\{a^3b,b^4\},\\
    &&\{a^2b^2,ab^3,b^4\}&\to \{a^2b^2,b^4\}.
  \end{align*}
  is in fact a complete Morse-closed Morse matching.
\end{proof}

\begin{proposition}\label{p:heightOnePrimes}
  Let $P$ be a prime of height one.  Then $P^{n}$ is Morse-closed for all $n$.
\end{proposition}
\begin{proof}
  $P^{n}$ is principal, so the empty matching is Morse-closed.
\end{proof}

\begin{theorem}\label{t:primePowers}
  Let $P$ be a monomial prime.  Then $P^{n}$ is Morse-closed if and only if one of the following holds.
  \begin{itemize}
  \item $n=1$.
  \item $P$ has height one.
  \item $P$ has height two and $n\leq 4$.
  \end{itemize}
\end{theorem}

\section{Classification of Morse-closed edge ideals}\label{s:classifyGraphs}

In this section, we classify the graphs whose edge ideals are Morse-closed.  The strategy is to identify a large enough collection of forbidden subgraphs.  For such an approach to work, we require that the Morse-closed property persists when passing to an induced subgraph.  We verify this requirement in Corollary \ref{c:inducedSubgraph} below.

\begin{definition}\label{d:MorseClosedGraph}
  Let $G$ be a simple graph, and $I=I_{G}$ its edge ideal.  We say that $G$ is \emph{Morse-closed} if $I$ is Morse-closed.
\end{definition}

\begin{corollary}\label{c:inducedSubgraph}
  Let $G$ be a simple graph.  If $G$ is Morse-closed, then every induced subgraph of $G$ is Morse-closed.  Equivalently, if any induced subgraph of $G$ is not Morse-closed, then $G$ is not Morse-closed.
\end{corollary}
\begin{proof}
  Apply Proposition \ref{p:restrictMultidegree}, with $m$ the product of the vertices in the induced subgraph.
\end{proof}

We now translate Lemma \ref{l:MorseElement} into the context of edge ideals.  Let $G$ be a simple graph, and $I=I_{G}$ be its edge ideal.  Observe that an edge is dominant if and only if it is a whisker.

\begin{lemma}\label{l:inducedC3P4}
 Let $G$ be a Morse-closed simple graph.  Then all induced copies of $C_{3}$, $C_{4}$, and $P_{4}$ share a common edge, which is not a whisker of $G$.
\end{lemma}
\begin{proof}
  Let $H$ be an induced copy of $C_{3}$, $C_{4}$, or $P_{4}$.  Let $\alpha$ be the multidegree of $H$ and $\sigma_{H}$ be the collection of edges of $H$.  Observe that $\sigma_{H}$ is the maximal subset of $\mathcal{G}(I)$ having multidegree $\alpha$.  On the other hand, $I_{H}$ is not dominant.  Consequently, $\sigma_{H}\in A^{+}$ for any complete Morse matching $A$.

  By Lemma \ref{l:MorseElement}, we conclude that every $\sigma_{H}$ shares a generator $f$ of $I_{G}$ which is not dominant.  The corresponding edge $e$ is thus not a whisker of $G$ and is contained in every $H$, as desired.
\end{proof}

Lemma \ref{l:inducedC3P4} allows us to classify the Morse-closed graphs on four vertices.

\begin{corollary}\label{c:4vertices}
  Let $G$ be a graph on four vertices.  Then $G$ is Morse-closed if and only if $G$ is not $K_{4}$.
\end{corollary}
\begin{proof}
  By Theorem \ref{t:4gens}, every graph with four or fewer edges is Morse-closed.  Up to isomorphism, the only graphs on 4 vertices with more than four edges are $K_{4}$ and the complement $H=(ab,bc,cd,da,ac)$ of a single edge.
  $K_{4}$ is not Morse-closed, since it has four induced copies of $C_{3}$ which do not share a common edge (Lemma~\ref{l:inducedC3P4}).
   To see that $H$ is Morse-closed,
    observe that the matching $A$ consisting of all homogeneous arrows of the form $(\sigma\to \sigma\smallsetminus\{ac\})$ is complete and Morse-closed.  (Equivalently, we may define $A^{+}$ to be either the collection of all sets containing $ac$ as a non-dominant generator, or the collection of all sets of cardinality at least three and containing $ac$, except for $\{ab,da,ac\}$ and $\{bc,cd,ac\}$.  Then $A$ is the collection of all arrows $(\sigma\to \sigma\smallsetminus\{ac\})$ with $\sigma\in A^{+}$.)
\end{proof}

  We now proceed to the classification of Morse-closed simple graphs.  We begin with connected graphs, and organize the classification by the type of cycles.

  \subsection{Trees}

  \begin{proposition}\label{p:paths}
    The path graph $P_{n}$ is Morse-closed if and only if $n\leq 5$.
  \end{proposition}
  \begin{proof}  By Corollary \ref{c:inducedSubgraph}, it suffices to show that $P_{5}$ is Morse-closed and $P_{6}$ is not.  Since $P_{5}$ contains only four edges, it is Morse-closed by Theorem \ref{t:4gens}.  Meanwhile, $P_{6}$ is not Morse-DG by Example \ref{e:P6NotDGMorse}, and consequently is not Morse-closed.
  \end{proof}

  Since all paths in a tree are induced, it follows that Morse-closed trees must have diameter at most four.

  \begin{proposition}\label{p:E5}
    The $E_{6}$ graph (see Figure~\ref{fig:E5}), consisting of five edges $(ab,bc,cd,de,cz)$, is not Morse-closed.
  \end{proposition}
  \begin{proof}  The induced subgraphs of multidegree $abcz$ and $cdez$ are both isomorphic to $P_{4}$, but intersect only in the whisker $cz$.  By Lemma \ref{l:inducedC3P4}, we conclude that $E_{6}$ is not Morse-closed.
  \end{proof}
  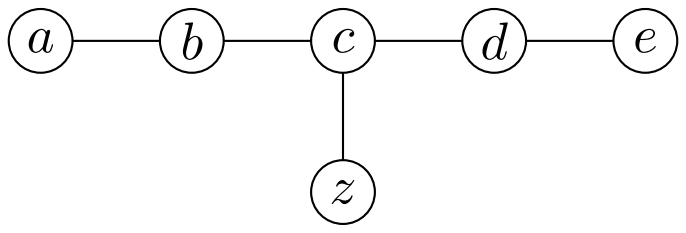
\begin{figure}[hbt!]
    \centering
    \begin{tikzpicture}[fill=white,radius=6pt]
      \draw (-2, 0) -- ( 2, 0);
      \draw ( 0, 0) -- ( 0,-1);

      \filldraw (-2, 0) circle node{$a$};
      \filldraw (-1, 0) circle node{$b$};
      \filldraw ( 0, 0) circle node{$c$};
      \filldraw ( 1, 0) circle node{$d$};
      \filldraw ( 2, 0) circle node{$e$};
      \filldraw ( 0,-1) circle node{$z$};
    \end{tikzpicture}
    \caption{The graph $E_{6}$.}\label{fig:E5}
  \end{figure}

  \begin{theorem}\label{t:classifyTrees}
    Suppose $G$ is a tree.  Then $G$ is Morse-closed if and only if it is one of the following:
    \begin{enumerate}
    \item A star:  $G$ has a vertex $b$ and an arbitrary collection of vertices $\{a_{i}\}$, and edges $a_{i}b$ for each $i$.
    \item A double broom graph of diameter three:  $G$ has vertices $b$, $c$, and arbitrary collections $\{a_{i}\}$ and $\{e_{j}\}$, with edges $bc$, and $a_{i}b$ and $ce_{j}$ for all $i$ and $j$.
    \item A double broom graph of diameter four:  $G$ has vertices $b$, $c$, $d$, and arbitrary collections $\{a_{i}\}$ and $\{e_{j}\}$, with edges $bc$, $cd$, and $a_{i}b$ and $de_{j}$ for all $i$ and $j$.
    \end{enumerate}
  \end{theorem}
  \begin{proof}  First, suppose $G$ is Morse-closed.  If $G$ has diameter at least five, then it contains an induced $P_{6}$, contradicting Proposition \ref{p:paths}.  If $G$ has diameter four, it has an induced copy of $P_{5}$; call this $H=\{ab,bc,cd,de\}$.  If $c$ has degree greater than $2$ in $G$, then there is another edge $cz$, and the induced subgraph on vertices $a,b,c,d,e,z$ is a copy of $E_{6}$, contradicting Proposition \ref{p:E5}.  We conclude that $c$ has degree two, so $G$ is a double broom graph in this case.  Finally, every tree of diameter three is a double broom graph, and every tree of diameter at most two is a star.
  For the converse, we may verify that the matchings described below are complete Morse-closed Morse matchings.
  \begin{enumerate}
      \item If $G$ is a star, then $I_{G}$ is dominant, so we may take $A$ empty.
      \item If $G$ is a double broom graph of diameter three, set $A$ equal to the set of arrows of the form $(\sigma\cup\{bc\}\mapsto \sigma)$, where $\sigma$ ranges over the nonempty sets missing $bc$. (See also Proposition~\ref{p:semiDominantMorseClosed})
      \item If $G$ is a double broom graph of diameter four, let $A$ be the union of the two collections $(\sigma\cup\{bc\}\mapsto \sigma)$ and $(\tau\cup\{cd\}\mapsto\tau)$, where $\sigma$ ranges over the subsets containing $cd$ and some $a_{i}b$ (but not $bc$), and $\tau$ ranges over the subsets containing $bc$ and some $de_{j}$ but no $a_{i}b$ (and also not $cd$).
  \end{enumerate}
  \end{proof}

  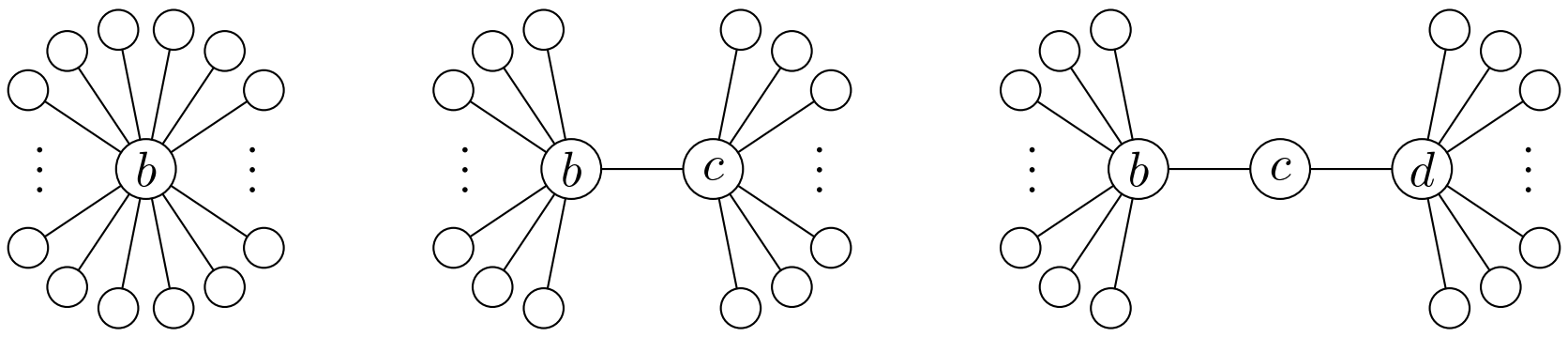
\begin{figure}[hbt!]
    \centering
    \begin{tikzpicture}[fill=white,radius=6pt]

      \begin{scope}[xshift=-4cm]
          \foreach \k in {1,2,3,4,5,6,9,10,11,12,13,14}{
            \draw
              (0,0) -- ({cos(2*pi*(\k+1/2)/16 * 180/pi)},
                        {sin(2*pi*(\k+1/2)/16 * 180/pi)});
            \filldraw
              ({cos( 2*pi*(\k+1/2)/16 * 180/pi )},
               {sin( 2*pi*(\k+1/2)/16 * 180/pi )}) circle[radius=4pt];
            }

          \filldraw (0,0) circle node{$b$};

          \node at (-0.75, 0.1) {$\vdots$};
          \node at ( 0.75, 0.1) {$\vdots$};
      \end{scope}

          \foreach \k in {4,5,6,9,10,11}{
            \draw    [xshift=-1cm]
              (0,0) -- ({cos(2*pi*(\k+1/2)/16 * 180/pi)},
                        {sin(2*pi*(\k+1/2)/16 * 180/pi)});
            \filldraw[xshift=-1cm]
              ({cos( 2*pi*(\k+1/2)/16 * 180/pi )},
               {sin( 2*pi*(\k+1/2)/16 * 180/pi )}) circle[radius=4pt];
            }

          \draw (-1, 0) -- ( 0, 0);

          \foreach \k in {1,2,3,12,13,14}{
            \draw
              (0,0) -- ({cos(2*pi*(\k+1/2)/16 * 180/pi)},
                        {sin(2*pi*(\k+1/2)/16 * 180/pi)});
            \filldraw
              ({cos( 2*pi*(\k+1/2)/16 * 180/pi )},
               {sin( 2*pi*(\k+1/2)/16 * 180/pi )}) circle[radius=4pt];
            }

          \filldraw[xshift=-1cm] (0,0) circle node{$b$};
          \filldraw              (0,0) circle node{$c$};

          \node[xshift=-1cm] at (-0.75, 0.1) {$\vdots$};
          \node              at ( 0.75, 0.1) {$\vdots$};

      \begin{scope}[xshift=4cm]
          \foreach \k in {4,5,6,9,10,11}{
            \draw    [xshift=-1cm]
              (0,0) -- ({cos( 2*pi*(\k+1/2)/16 * 180/pi )},
                        {sin( 2*pi*(\k+1/2)/16 * 180/pi )});
            \filldraw[xshift=-1cm]
              ({cos( 2*pi*(\k+1/2)/16 * 180/pi )},
               {sin( 2*pi*(\k+1/2)/16 * 180/pi )}) circle[radius=4pt];
            }

          \draw (-1, 0) -- ( 1, 0);

          \foreach \k in {1,2,3,12,13,14}{
            \draw    [xshift= 1cm]
              (0,0) -- ({cos( 2*pi*(\k+1/2)/16 * 180/pi )},
                        {sin( 2*pi*(\k+1/2)/16 * 180/pi )});
            \filldraw[xshift= 1cm]
              ({cos( 2*pi*(\k+1/2)/16 * 180/pi )},
               {sin( 2*pi*(\k+1/2)/16 * 180/pi )}) circle[radius=4pt];
            }

          \filldraw[xshift=-1cm] (0,0) circle node{$b$};
          \filldraw              (0,0) circle node{$c$};
          \filldraw[xshift= 1cm] (0,0) circle node{$d$};

          \node[xshift=-1cm] at (-0.75, 0.1) {$\vdots$};
          \node[xshift= 1cm] at ( 0.75, 0.1) {$\vdots$};
      \end{scope}

    \end{tikzpicture}
    \caption{A star graph and double broom graphs.}
  \end{figure}

  \subsection{Non-chordal graphs}

  It turns out that the only connected non-chordal Morse-closed graph is the 4-cycle.

  \begin{proposition}\label{p:inducedC4}
    Suppose that $G$ is a connected simple graph and has a proper induced 4-cycle.  Then $G$ is not Morse-closed.
  \end{proposition}

  \begin{proof}  Let $H$ be the induced 4-cycle on vertices $a,b,c,d$, with edges $\{ab,bc,cd,da\}$.  Since $H$ is proper there is another vertex; since $G$ is connected, there is without loss of generality an edge $de$.  Since $G$ is not chordal, there cannot be edges connecting $e$ to $a$ or to $c$.  In particular, the induced subgraph $G'$ on vertices $\{a,b,c,d,e\}$  consists of either the five edges $\{ab,bc,cd,da,de\}$ or the six edges $\{ab,bc,cd,da,de,eb\}$.  In the first case the two induced copies of $P_{4}$ (on $abde$ and $bcde$) intersect only in a whisker.  In the second case, the three induced copies of $C_{4}$ (on $abcd$, $abde$, and $bcde$) do not share a common edge.  We conclude by Lemma \ref{l:inducedC3P4} that $G'$ is not Morse-closed, and by Corollary \ref{c:inducedSubgraph} that $G$ is not Morse-closed.
  \end{proof}

  \begin{theorem}\label{t:classifyNonChordal}
    Suppose that $G$ is a connected non-chordal graph.  Then $G$ is Morse-closed if and only if $G\cong C_{4}$.
  \end{theorem}
  \begin{proof}  Suppose $G$ is a connected non-chordal graph which is not isomorphic to $C_{4}$.  If $G$ contains a proper induced $4$-cycle, then $G$ is not Morse-closed by Proposition \ref{p:inducedC4}.  Otherwise, $G$ contains an induced $n$-cycle for some $n\geq 5$.    Choosing any four consecutive vertices of this cycle yields an induced copy of $P_{4}$, and these copies of $P_{4}$ have trivial intersection.  Thus by Lemma \ref{l:inducedC3P4} and Corollary \ref{c:inducedSubgraph}, $G$ is not Morse-closed.
  \end{proof}

  \subsection{Chordal graphs}

  Finally, suppose that $G$ is a connected chordal graph which is not a tree.  Then $G$ contains a copy of $C_{3}$, whose vertices we name $a$, $b$, $c$.  If $C$ is a proper subgraph of $G$, then there are strong restrictions on what other edges are available.

\begin{figure}[hbt!]
    \centering
    \begin{tikzpicture}[scale=0.75,fill=white,radius=8pt]

      \begin{scope}[xshift=-5cm]
          \draw (0,0) -- (-1-1/2,{ sqrt(3)/2}) -- (-1-1/2,{-sqrt(3)/2}) -- cycle;
          \draw (0,0) -- ( 1+1/2,{ sqrt(3)/2}) -- ( 1+1/2,{-sqrt(3)/2});

          \filldraw                 (0,0) circle node{$a$};
          \filldraw (-1-1/2,{ sqrt(3)/2}) circle node{$b$};
          \filldraw (-1-1/2,{-sqrt(3)/2}) circle node{$c$};
          \filldraw ( 1+1/2,{ sqrt(3)/2}) circle node{$x$};
          \filldraw ( 1+1/2,{-sqrt(3)/2}) circle node{$w$};
      \end{scope}

          \draw (1,0) -- (-1/2,{ sqrt(3)/2}) -- (-1/2,{-sqrt(3)/2}) -- cycle;
          \draw (1,0) -- ({1+sqrt(3)/2},0);
          \draw (-1/2,{ sqrt(3)/2}) -- ({-1/2*(1+sqrt(3)/2)},{ sqrt(3)/2*(1+sqrt(3)/2)});
          \draw (-1/2,{-sqrt(3)/2}) -- ({-1/2*(1+sqrt(3)/2)},{-sqrt(3)/2*(1+sqrt(3)/2)});

          \filldraw                (  1  ,  0 )                       circle node{$a$};
          \filldraw                (-1/2 ,{ sqrt(3)/2})               circle node{$b$};
          \filldraw                (-1/2 ,{-sqrt(3)/2})               circle node{$c$};
          \filldraw       ( {1+sqrt(3)/2},  0 )                       circle node{$x$};
          \filldraw ({-1/2*(1+sqrt(3)/2)},{ sqrt(3)/2*(1+sqrt(3)/2)}) circle node{$y$};
          \filldraw ({-1/2*(1+sqrt(3)/2)},{-sqrt(3)/2*(1+sqrt(3)/2)}) circle node{$z$};

      \begin{scope}[xshift= 5cm]
          \draw ( 1, 0) -- ( 0, 1) -- (-1, 0) -- ( 0,-1) -- cycle;
          \draw ( 0, 1) -- ( 0,-1);
          \draw ( 1, 0) -- ({1+sqrt(2)}, 0);

          \filldraw          ( 1, 0) circle node{$c$};
          \filldraw          ( 0, 1) circle node{$a$};
          \filldraw          (-1, 0) circle node{$d$};
          \filldraw          ( 0,-1) circle node{$b$};
          \filldraw ({1+sqrt(2)}, 0) circle node{$z$};
      \end{scope}

    \end{tikzpicture}
    \caption{The tadpole, net, and kite graphs.}\label{fig:tadnetkite}
  \end{figure}
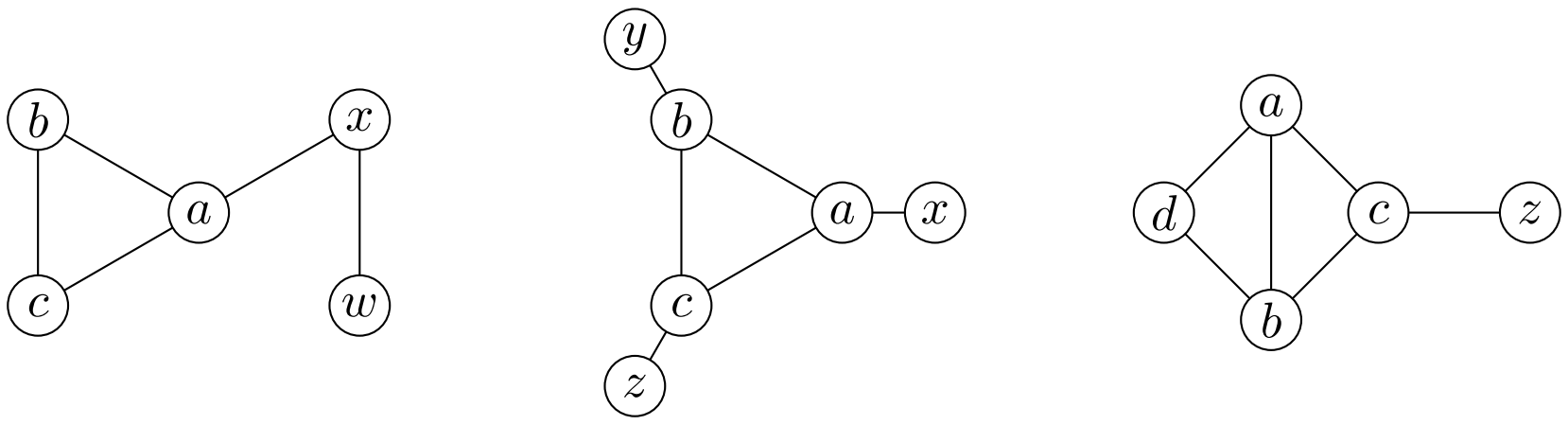

  \begin{lemma}\label{l:forbiddenChordals}
    The following graphs (see Figure~\ref{fig:tadnetkite}) are not Morse-closed:
    \begin{enumerate}
    \item The tadpole graph, consisting of $C_{3}$ and a whisker of length two:  $(ab,bc,ca, ax, xw)$.
    \item The net graph, consisting of $C_{3}$ and a whisker at each vertex: $(ab,bc,ca, ax, by,cz)$.
    \item The kite graph, consisting of two triangles with a shared edge and a whisker off one of the non-common vertices:  $(ab,bc,ca, bd, da, cz)$.
    \end{enumerate}
  \end{lemma}
  \begin{proof}
    For the tadpole graph, observe that the two induced copies of $P_{4}$ (on $abxw$ and $acxw$ and the induced $C_{3}$ (on $abc$) do not share a common edge.  By Lemma \ref{l:inducedC3P4}, the tadpole is not Morse-closed.

    For the net graph, observe that the three induced copies of $P_{4}$ (on $abxy$, $bcyz$, and $acxz$) do not share a common edge.  By Lemma \ref{l:inducedC3P4}, the net is not Morse-closed.

    For the kite graph, observe that the two induced copies of $P_{4}$ (on $acdz$ and $bcdz$) share only the edge $cz$, which is a whisker.  By Lemma \ref{l:inducedC3P4}, the kite is not Morse-closed.
  \end{proof}

  Since all triangles must share a single edge by Lemma \ref{l:inducedC3P4}, the only chordal graphs with an induced $C_{3}$ but without an induced subgraph forbidden by Lemma \ref{l:forbiddenChordals} consist of (up to symmetry) the edge $ab$ together with an arbitrary collection of whiskers $x_{i}$ connected only to $a$, an arbitrary collection of whiskers $y_{j}$ connected only to $b$, and an arbitrary nonempty collection of ears $c_{k}$ connected to both $a$ and $b$ but nothing else. Such graphs are called ``Lyubeznik graphs'' because they are minimally resolved by a Lyubeznik resolution.  (See \cite{No} for the Lyubeznik resolution and \cite{CHM}*{Theorem 31} for Lyubeznik graphs.)

  \begin{definition}\label{d:LyubeznikGraph}
    A \emph{Lyubeznik graph} of type $(r,s,t)$ is a graph consisting of $r+s+t+2$ vertices named $a$, $b$, $x_{1},\dots, x_{r}$, $c_{1},\dots, c_{s}$, $y_{1},\dots, y_{t}$ and $2r+s+t+1$ edges, namely $ab$ and $ac_{i}$, $bc_{i}$, $ax_{j}$, $by_{k}$ for all $i,j,k$.
  \end{definition}

  \begin{figure}[h]
    \centering
    \begin{tikzpicture}
      \draw (-1,   0) -- ( 1,   0);
      \draw (-1,   0) -- ( 0,-1/2) -- ( 1,   0) -- ( 0, 1/2) -- cycle;
      \draw (-1,   0) -- ( 0,-5/4) -- ( 1,   0) -- ( 0, 5/4) -- cycle;
      \draw (-2,-1/2) -- (-1,   0) -- (-2, 1/2);
      \draw ( 2,-3/4) -- ( 1,   0) -- ( 2, 3/4);
      \draw ( 2,   0) -- ( 1,   0);

      \filldraw[fill=white] (-1, 0) circle[radius=6pt] node{$a$};
      \filldraw[fill=white] ( 1, 0) circle[radius=6pt] node{$b$};

      \filldraw[fill=white] ( 0, 5/4) circle[radius=7pt] node{$c_1$};
      \filldraw[fill=white] ( 0, 1/2) circle[radius=7pt] node{$c_2$};
      \filldraw[fill=white] ( 0,-1/2) circle[radius=7pt] node{$c_3$};
      \filldraw[fill=white] ( 0,-5/4) circle[radius=7pt] node{$c_4$};
      \filldraw[fill=white] (-2, 1/2) circle[radius=7pt] node{$x_1$};
      \filldraw[fill=white] (-2,-1/2) circle[radius=7pt] node{$x_2$};
      \filldraw[fill=white] ( 2, 3/4) circle[radius=7pt] node{$y_1$};
      \filldraw[fill=white] ( 2,   0) circle[radius=7pt] node{$y_2$};
      \filldraw[fill=white] ( 2,-3/4) circle[radius=7pt] node{$y_3$};
    \end{tikzpicture}
    \caption{A Lyubeznik graph of type $(2,4,3)$.}
  \end{figure}
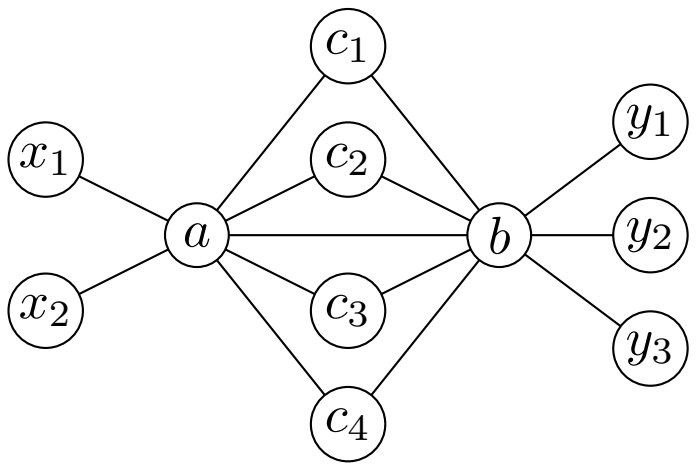

  \begin{theorem}\label{t:classifyChordal}
    Suppose that $G$ is a connected chordal graph, and is not a tree.  Then $G$ is Morse-closed if and only if $G$ is a Lyubeznik graph of type $(r,s,t)$ for $r\geq 0$, $s\geq 1$, $t\geq 0$.
  \end{theorem}
  \begin{proof}
    If $G$ is Morse-closed, then by Lemma \ref{l:forbiddenChordals} and the subsequent discussion $G$ must be Lyubeznik.

    Conversely, suppose $G$ is Lyubeznik of type $(r,s,t)$.  Then by the proof of \cite{CHM}*{Proposition 30} the matching $A$ consisting of all arrows $(\sigma\cup \{ab\}\to \sigma)$ such that $ab\not\in \sigma$ and $ab$ divides $\mdeg\sigma$ is a complete Morse matching.  This matching is immediately Morse-closed.   \end{proof}

  Putting everything together, we have proven the following classification:

  \begin{theorem}\label{t:classifyMorseClosed}
    Suppose that $G$ is a connected simple graph.  Then $G$ is Morse-closed if and only if $G$ is isomorphic to one of the following:
    \begin{itemize}
    \item An isolated vertex.
    \item A 4-cycle $C_{4}$.
    \item A Lyubeznik graph of type $(r,s,t)$ for some $r,s,t\geq 0$.
    \item A double broom graph of diameter four.
    \end{itemize}
  \end{theorem}

  \begin{proof}
    An $n$-pointed star is Lyubeznik of type $(n-1,0,0)$, and a double broom graph of diameter three is Lyubeznik of type $(r,0,t)$ (with $r,t\geq 1$).
  \end{proof}

  \subsection{Disconnected graphs}

  \begin{proposition}\label{p:disconnectedGraphs}
    Let $G$ be a simple graph.  Then $G$ is Morse-closed if and only if all but one connected component of $G$ is a star, and the remaining component is Morse-closed.
  \end{proposition}

  \begin{proof}
    Suppose that $G$ has two components $G_{1}$ and $G_{2}$ which are not stars.  Then there are induced subgraphs $H_{1}\subset G_{1}$ and $H_{2}\subset G_{2}$ which are isomorphic to $C_{3}$, $C_{4}$, or $P_{4}$.  These subgraphs are disjoint, so by Lemma \ref{l:inducedC3P4} $G$ is not Morse-closed.

    Conversely, suppose that $G$ has one Morse-closed connected component $H$ and the remaining components are an arbitrary collection of stars $G_{i}=\{x_{i}y_{ij}\}$.  Let $A$ be a Morse-closed matching for $H$.  Define a matching $A'$ consisting of all arrows $(\sigma^{+}\cup\tau\to \sigma^{-}\cup\tau)$ such that $(\sigma^{+}\to \sigma^{-})\in A$ and $\tau$ is an arbitrary subset of the edges of the stars.  Then, inducting on Lemma \ref{l:MorseClosedPlusDominant}, $A'$ is a Morse-closed matching for $G$.
  \end{proof}

  \section{Powers of edge ideals}\label{s:classifyGraphPowers}

In this section, we show that almost no nontrivial powers of edge ideals are Morse-closed.

\begin{lemma}\label{l:MorseClosedPowersMinors}
Let $H$ be an induced subgraph of $G$.  If $I_{G}^{n}$ is Morse-closed, then $I_{H}^{n}$ is also Morse-closed.
\end{lemma}
\begin{proof}
  Let $m$ be the multidegree of $H$ (i.e., $I_{H}=(I_{G})_{\leq m}$.)  Then $I_{H}^{n}=(I_{G}^{n})_{\leq m^{n}}$.  The result follows from Proposition \ref{p:restrictMultidegree}.
\end{proof}

\begin{lemma}\label{lem:P4-C3-C4-square-not-Morse-closed}
    Let $G$ be $P_4$, $C_3$, or $C_4$. Then $I_G^2$ is not Morse-closed.
\end{lemma}

\begin{proof}
  Write $P_{4}=(ab,bc,cd)$, so that $I=I_{P_{4}}^{2}=(a^{2}b^{2},ab^{2}c,abcd,b^{2}c^{2},bc^{2}d,c^{2}d^{2})$.  Observe that

  \begin{align*}
    I_{\leq a^2b^2cd} &=  (a^2b^2,ab^2c,abcd)\\
    I_{\leq abc^{2}d^{2}} &=(abcd,bc^{2}d,c^{2}d^{2})\\
    I_{\leq a^{2}b^{2}c^{2}} &=(a^{2}b^{2},ab^{2}c,b^{2}c^{2}).
  \end{align*}
  Each of these minors is not dominant (with non-dominant generators $ab^{2}c$, $bc^{2}d$, and $ab^{2}c$, respectively), so, if $A$ is any complete Morse matching for $I$, $A^{+}$ must contain all three of $\{a^2b^2,ab^2c,abcd\}$, $\{abcd,bc^{2}d,c^{2}d^{2}\}$, $\{a^{2}b^{2},ab^{2}c,b^{2}c^{2}\}$.  Since these three sets have empty intersection, it follows by Lemma \ref{l:MorseElement} that $A$ cannot be Morse-closed.  In particular, $I$ is not Morse-closed.

  Next, write $C_{3}=(ab,bc,ac)$, so that $J=I_{C_{3}}^{2}=(a^{2}b^{2},ab^{2}c,a^{2}bc,b^{2}c^{2},abc^{2},a^{2}c^{2}$.  Observe that
  \begin{align*}
    J_{\leq a^{2}b^{2}c}&=(a^{2}b^{2},ab^{2}c,a^{2}bc)\\
    J_{\leq a^{2}bc^{2}}&=(a^{2}bc,abc^{2},a^{2}c^{2})\\
    J_{\leq ab^{2}c^{2}}&=(ab^{2}c,b^{2}c^{2},abc^{2})
  \end{align*}
  are all non-dominant (with all three generators non-dominant in each case) and have empty intersection.  It follows from Lemma \ref{l:MorseElement} as above that $J$ is not Morse-closed.

  Finally, write $C_{4}=(ab,bc,cd,ad)$ and set $K=I_{C_{4}}^{2}$.  Observe that
  \begin{align*}
    K_{\leq a^{2}b^{2}c^{2}}&=(a^{2}b^{2},ab^{2}c,b^{2}c^{2})\\
    K_{\leq b^{2}c^{2}d^{2}}&=(b^{2}c^{2},bc^{2}d,c^{2}d^{2})\\
    K_{\leq a^{2}c^{2}d^{2}}&=(c^{2}d^{2},acd^{2},a^{2}d^{2})
  \end{align*}
  are all non-dominant (with non-dominant generators $ab^{2}c$, $bc^{2}d$, and $acd^{2}$, respectively) and have empty intersection.  It follows from Lemma \ref{l:MorseElement} that $K$ is not Morse-closed.
\end{proof}

\begin{lemma}\label{lem:P4-C3-C4-powers-not-Morse-closed}
    Let $G$ be $P_4$, $C_3$, or $C_4$. Then $I_G^n$ is not Morse-closed for any $n\geq 2$.
\end{lemma}

\begin{proof}
    By \cite{CHM}*{Proposition 24}, there exist a monomial $f$ and a multidegree $m$ such that $(I_G^{n+1})_{\leq m} = fI_G^n$. The result then follows inductively from Proposition~\ref{p:restrictMultidegree} and Lemma \ref{lem:P4-C3-C4-square-not-Morse-closed}.
\end{proof}

We conclude that the only graphs $G$ whose edge ideals have Morse-closed powers are (disjoint unions of) stars.  But for our purposes the star graph $K_{1,q}$ is essentially a complete intersection of height $q$.

\begin{lemma}\label{l:starIsPrime}
  Let $I_{q}$ be the edge ideal of the $q$-pointed star graph $K_{1,q}$, and let $P_{q}$ be the monomial prime $(x_{1},\dots, x_{q})$.  For any $n$, $I_{q}^{n}$ is Morse-closed if and only if $P_{q}^{n}$ is Morse-closed.
\end{lemma}
\begin{proof}  Write $I_{K_{1,q}}=(yx_{1},\dots, yx_{q})$.  Then $I_{K_{1,q}}=yP_{q}$, and $I_{K_{1,q}}^{n}=y^{n}P_{q}^{n}$.  The result follows from Lemma \ref{l:IandmI}.
\end{proof}

\begin{corollary}\label{c:powersOfStars}Let $G=K_{1,q}$ be a star graph, and $I=I_{G}$.  Then $I^{n}$ is Morse-closed if and only if one of the following holds:
  \begin{itemize}
  \item $q=1$.
  \item $q=2$ and $n\leq 4$.
  \item $n=1$.
  \end{itemize}
\end{corollary}
\begin{proof}
  Apply Lemma \ref{l:starIsPrime} with Propositions \ref{p:heightOnePrimes}, \ref{p:heightTwoPrimes}, and \ref{p:heightThreePrimes}.
\end{proof}

\begin{proposition}\label{p:threeComponentsPowers}Let $G=P_2\coprod P_2\coprod P_2$.  Then $I_{G}^{n}$ is not Morse-closed for any $n\geq 2$.
\end{proposition}
\begin{proof} Let $I_G=(ab,cd,ef)$. Observe that the minors
  \begin{align*}
    (I_{G}^{n})_{\leq (ab)^{n}(cd)^{2}}&=(a^{n}b^{n},a^{n-1}b^{n-1}cd, a^{n-2}b^{n-2}c^{2}d^{2})\\
    (I_{G}^{n})_{\leq (ab)^{n}(ef)^{2}}&=(a^{n}b^{n},a^{n-1}b^{n-1}ef, a^{n-2}b^{n-2}e^{2}f^{2})\\
    (I_{G}^{n})_{\leq (cd)^{n}(ef)^{2}}&=(c^{n}d^{n},c^{n-1}d^{n-1}ef, c^{n-2}d^{n-2}e^{2}f^{2})
  \end{align*}
  are non-dominant with disjoint generating sets.  By Lemma \ref{l:MorseElement}, $I_{G}^{n}$ is not Morse-closed.
\end{proof}

\begin{proposition}\label{p:P2P3Powers}Let $G=P_{2}\coprod P_{3}$.  Then $I_{G}^{n}$ is not Morse-closed for any $n\geq 2$.
\end{proposition}
\begin{proof}
We may write $I_{G}=(ab,cd,de)$.  Observe that the minors
  \begin{align*}
    (I_{G}^{n})_{\leq (ab)^{n}(cd)^{2}}&=(a^{n}b^{n},a^{n-1}b^{n-1}cd, a^{n-2}b^{n-2}c^{2}d^{2})\\
    (I_{G}^{n})_{\leq (ab)^{n}(de)^{2}}&=(a^{n}b^{n},a^{n-1}b^{n-1}de, a^{n-2}b^{n-2}d^{2}e^{2})\\
    (I_{G}^{n})_{\leq (cd)^{n}(de)^{2}}&=(c^{n}d^{n},c^{n-1}d^{n}e, c^{n-2}d^{n}e^{2})
  \end{align*}
  are non-dominant with disjoint generating sets.  By Lemma \ref{l:MorseElement}, $I_{G}^{n}$ is not Morse-closed.
\end{proof}

We are now ready to prove our main result of this section.

\begin{theorem}
    Let $G$ be a simple graph with no isolated vertices, and $n\geq 2$ an integer. Then $I_G^n$ is Morse-closed if and only if one of the following holds:
    \begin{enumerate}
        \item $G$ has at most one edge;
        \item $G$ has two edges and $n\leq 4$.
    \end{enumerate}
\end{theorem}

\begin{proof}
  If $G$ has no edges, then $I_{G}^{n}=(0)$ is Morse-closed.

  If $G$ has one edge, then $I_{G}^{n}$ is Morse-closed by Corollary \ref{c:powersOfStars}.

  If $G$ has two edges, then either $G=K_{1,2}$ is a star or $G=P_{2}\coprod P_{2}$.  If $G=K_{1,2}$, we may apply Corollary \ref{c:powersOfStars}.  If $G$ consists of two disjoint edges, then $I_{G}$ is a complete intersection of height two, so the lcm lattice of $I_{G}^{n}=(uv,xy)^n$ is isomorphic to the lcm lattice of $(a,b)^{n}$.  We may apply the same argument as in the proof of Proposition \ref{p:heightTwoPrimes} (replacing $a$ with $uv$ and $b$ with $xy$ throughout).

  If $G$ has three or more edges and is a star graph, apply Corollary \ref{c:powersOfStars}.
  Otherwise apply Lemma \ref{l:MorseClosedPowersMinors} with Lemma \ref{lem:P4-C3-C4-powers-not-Morse-closed} (if any component contains three edges), Proposition \ref{p:P2P3Powers} (if $G$ has two components), or Proposition \ref{p:threeComponentsPowers} (if $G$ has at least three components.).
\end{proof}

\end{document}